\pdfoutput=1
\documentclass[11pt]{article}
\usepackage[T1]{fontenc}
\usepackage{lmodern}
\usepackage{amsmath,amssymb,amsthm,mathtools}
\usepackage[a4paper,margin=1in]{geometry}
\usepackage{microtype}
\usepackage{enumitem}
\usepackage[hidelinks]{hyperref}
\numberwithin{equation}{section}
\newtheorem{theorem}{Theorem}[section]
\newtheorem{lemma}[theorem]{Lemma}
\newtheorem{proposition}[theorem]{Proposition}
\newtheorem{corollary}[theorem]{Corollary}
\theoremstyle{definition}
\newtheorem{assumption}[theorem]{Assumption}

\theoremstyle{remark}
\newtheorem{remark}[theorem]{Remark}
\DeclareMathOperator{\supp}{supp}
\DeclareMathOperator{\rank}{rank}
\DeclareMathOperator{\conv}{conv}
\newcommand{\R}{\mathbb R}
\newcommand{\C}{\mathbb C}
\newcommand{\Sphere}{\mathbb S^2}
\newcommand{\F}{\mathcal F}
\newcommand{\dd}{\,\mathrm d}
\newcommand{\norm}[1]{\left\lVert #1\right\rVert}
\newcommand{\BC}{\mathsf b}
\newcommand{\Dir}{\mathsf D}
\newcommand{\Neu}{\mathsf N}
\setlist[enumerate]{label=(\roman*),leftmargin=2.1em}

\title{Uniqueness and Lipschitz Stability in Inverse Obstacle Scattering from Finitely Many Random Far-Field Measurements}
\author{Huaian Diao\qquad Yichong Lu\\[0.5em]
\small School of Mathematics, Jilin University, Changchun 130012, P.R. China}
\date{}

\begin{document}
\maketitle
\begingroup
\makeatletter
\let\@footnotetext\H@@footnotetext
\renewcommand{\@makefntext}[1]{\noindent #1}
\makeatother
\renewcommand{\thefootnote}{}
\footnotetext{Email: \href{mailto:diao@jlu.edu.cn}{diao@jlu.edu.cn} (H.~Diao)\newline The work of H.~Diao was supported by the National Natural Science Foundation of China (No.~12371422) and the Fundamental Research Funds for the Central Universities, JLU.}
\endgroup

\begin{abstract}
We study the recovery of three-dimensional star-shaped obstacles from
finitely many complex far-field values at a fixed wavenumber. The boundary
condition is known and is either Dirichlet or Neumann. For a radial
parametrization by $d$ spherical harmonics, we prove that $2d+1$ random
pairs of incident and observation directions almost surely distinguish
all admissible obstacles. If at most $s$ coefficients are nonzero, $2s+1$
pairs suffice, regardless of the ambient dimension. In both cases, the same
sample counts yield almost sure inverse Lipschitz stability on every compact
subset of the parameter space, even when the support of the coefficients
varies. The pairs are drawn independently from a common law absolutely
continuous with respect to product surface measure, which allows for
limited apertures. The proof combines joint real analyticity of the
far-field pattern with dimension estimates for subanalytic sets.
For stability, we prove injectivity of the linearized far-field map.
A single incident plane wave suffices in the sound-soft case. In the
sound-hard case, we use completeness of the boundary traces of the total
fields as the incident direction varies. The results hold for every
positive wavenumber.
\end{abstract}

\begingroup

\par
\endgroup

\section{Introduction}\label{sec:intro}

\subsection{Mathematical model and inverse problem}\label{subsec:intro-model}
Let $D\subset\R^3$ be a bounded $C^{2,\beta}$ domain, $0<\beta<1$,
with connected exterior $\R^3\setminus\overline D$. We seek to determine
$D$ from acoustic far-field measurements. In a homogeneous medium of
sound speed $c_0>0$, a time-harmonic pressure field
$P(x,t)=\operatorname{Re}(e^{-i\omega t}u(x))$ satisfies the wave equation
if its amplitude $u$ satisfies the Helmholtz equation with wavenumber
$k=\omega/c_0>0$. For an incident direction
$\theta\in\Sphere:=\{x\in\R^3:|x|=1\}$, the plane wave
\begin{equation}\label{eq:incident}
 u^i(x,\theta)=e^{ikx\cdot\theta}\qquad(x\in\R^3)
\end{equation}
excites a scattered field $u_{D,\BC}^s=u_{D,\BC}^s(\cdot,\theta)$ and a total
field $u_{D,\BC}=u^i+u_{D,\BC}^s$ satisfying the exterior Helmholtz equation
\begin{equation}\label{eq:scattering-two}
 (\Delta+k^2)u_{D,\BC}=0\qquad\text{in }\R^3\setminus\overline D,
\end{equation}
where $\Delta$ is the spatial Laplacian in $x\in\R^3$. On $\partial D$,
$u_{D,\BC}$ satisfies one of two boundary conditions indexed by
$\BC\in\{\Dir,\Neu\}$,
\begin{equation}\label{eq:boundary-two}
 \begin{cases}
 u_{D,\Dir}=0&\text{on }\partial D,\\
 \partial_{\nu_D}u_{D,\Neu}=0&\text{on }\partial D,
 \end{cases}
\end{equation}
where $\BC=\Dir$ denotes the sound-soft (Dirichlet, pressure-release) condition,
$\BC=\Neu$ denotes the sound-hard (Neumann, rigid-wall) condition, and $\nu_D$
denotes the outward unit normal to $\partial D$ pointing into
$\R^3\setminus\overline D$.

Under the time-harmonic convention $e^{-i\omega t}$, the scattered field
$u_{D,\BC}^s$ is outgoing and decays as $|x|\to\infty$, satisfying the
Sommerfeld radiation condition
\begin{equation}\label{eq:sommerfeld}
 \lim_{r\to\infty}r(\partial_ru_{D,\BC}^s-iku_{D,\BC}^s)=0,\qquad r=|x|,
\end{equation}
uniformly in the observation direction $\hat x:=x/|x|\in\Sphere$, where
$\partial_r:=\hat x\cdot\nabla$ denotes the radial derivative; this same
$e^{-i\omega t}$ convention fixes the sign of the exterior spherical
Dirichlet-to-Neumann (DtN) operator used in Section~\ref{sec:analytic}. For
every $\BC\in\{\Dir,\Neu\}$, every $\theta\in\Sphere$, and every fixed $k>0$,
the exterior boundary-value problem
\eqref{eq:scattering-two}--\eqref{eq:sommerfeld} admits a unique classical
radiating (outgoing, decaying) solution
$u_{D,\BC}^s(\cdot,\theta)\in C^2(\R^3\setminus\overline D)\cap
C^1(\R^3\setminus D)\subset H^1_{\mathrm{loc}}(\R^3\setminus\overline D)$
\cite[Chapter~3]{ColtonKress2013}. As $|x|\to\infty$, the scattered field
admits the far-field expansion
\begin{equation}\label{eq:farfield}
 u_{D,\BC}^s(x,\theta)
 =\frac{e^{ik|x|}}{|x|}
  \left(u_{D,\BC}^\infty(\hat x,\theta)+O(|x|^{-1})\right),
 \qquad \hat x=\frac{x}{|x|},
\end{equation}
uniformly in $\hat x\in\Sphere$; this defines the complex-valued far-field
pattern $u_{D,\BC}^\infty(\hat x,\theta)$ on the compact manifold of direction
pairs and its continuous-function space
\begin{equation}\label{eq:direction-space}
 Z:=\Sphere\times\Sphere,\qquad C(Z):=C(Z;\C),
\end{equation}
where $C(Z)$ carries the supremum norm. For a fixed boundary condition
$\BC\in\{\Dir,\Neu\}$ and each admissible obstacle $D$, its complete far-field
pattern $(\hat x,\theta)\mapsto u_{D,\BC}^\infty(\hat x,\theta)$ belongs to
$C(Z)$.

\begin{remark}\label{remark:no-resonance}
The exterior problems \eqref{eq:scattering-two}--\eqref{eq:sommerfeld}
are uniquely solvable for every $k>0$, even when $k^2$ is an interior
Dirichlet or Neumann eigenvalue of $-\Delta$ in $D$. Such eigenvalues
can cause spurious resonances in standard boundary integral equations
\cite[Chapter~3]{ColtonKress2013}. The DtN formulation in
Section~\ref{sec:analytic} remains invertible at these wavenumbers.
\end{remark}

We assume that $k$ and the boundary condition $\BC\in\{\Dir,\Neu\}$ are
known. The full far-field pattern on $Z$ determines $D$ uniquely. Here
one measurement is the complex value $u_{D,\BC}^\infty(\hat x,\theta)$,
including phase, at one pair $(\hat x,\theta)\in Z$.
For any finite $M$, the class of smooth obstacles contains
continuous injective families parametrized by open subsets of $\R^{2M+1}$,
for example, small radial perturbations of a sphere in $2M+1$ independent
spherical harmonics. By invariance of domain, no continuous map from such
a family into $\C^M$ can be injective.

We therefore restrict the shape to a finite-dimensional family of
star-shaped obstacles $D_\alpha$. Fix an
integer $d\ge 1$, a real reference radius $r_0\in C^{2,\beta}(\Sphere)$
satisfying $\min_{\Sphere}r_0>r_*>0$ for a constant $r_*>0$, and linearly
independent real spherical harmonics $Y_1,\ldots,Y_d\in C^\infty(\Sphere)$. We
define
\begin{align}
 r_\alpha(\omega)&:=r_0(\omega)+\sum_{j=1}^d\alpha_jY_j(\omega)
 \qquad(\alpha\in\R^d,\ \omega\in\Sphere),        \label{eq:intro-radius}\\
 \Theta&:=\{\alpha\in\R^d:\min_{\omega\in\Sphere}r_\alpha(\omega)>r_*\},
                                                   \label{eq:intro-theta}\\
 \partial D_\alpha&:=\{r_\alpha(\omega)\omega:\omega\in\Sphere\},\qquad
 D_\alpha:=\{t\omega:\omega\in\Sphere,\ 0\le t<r_\alpha(\omega)\}
 \quad(\alpha\in\Theta);                           \label{eq:intro-domain}
\end{align}
we verify in Section~\ref{sec:model} that $\Theta$ is open and convex and that
each $D_\alpha$ ($\alpha\in\Theta$) is a bounded connected $C^{2,\beta}$ domain
with connected exterior (Proposition~\ref{proposition:geometry}). Consequently,
the direct scattering problems
\eqref{eq:scattering-two}--\eqref{eq:sommerfeld} and the far-field expansion
\eqref{eq:farfield} apply to $D=D_\alpha$ for every $\alpha\in\Theta$ and
$\BC\in\{\Dir,\Neu\}$. We write $u_{\alpha,\BC}:=u_{D_\alpha,\BC}$,
$u_{\alpha,\BC}^s:=u_{D_\alpha,\BC}^s$, and $\nu_\alpha:=\nu_{D_\alpha}$ for
the corresponding total field, scattered field, and outward unit normal on
$\partial D_\alpha$, and define the parameter-indexed far-field pattern and
complete far-field maps
\begin{align}
 u_{\alpha,\BC}^\infty &:= u_{D_\alpha,\BC}^\infty,\qquad
 u_{\alpha,\BC}^\infty(z):=u_{\alpha,\BC}^\infty(\hat x,\theta)
 \quad\bigl(z=(\hat x,\theta)\in Z\bigr),           \label{eq:ff-abbrev}\\
 \F_\BC:\Theta\longrightarrow C(Z),\qquad
 \F_\BC(\alpha)&:=u_{\alpha,\BC}^\infty.             \label{eq:full-map}
\end{align}
We suppress the dependence of the fields and forward maps on the fixed
wavenumber $k>0$. For obstacles with at most $s$ active modes ($1\le s\le d$) in
the dictionary $Y_1,\ldots,Y_d$, we also study the generally nonconvex
$s$-sparse subset
\begin{equation}\label{eq:sparse}
 \supp\alpha:=\{j\in\{1,\ldots,d\}:\alpha_j\ne 0\},\qquad
 \Theta_s:=\{\alpha\in\Theta:|\supp\alpha|\le s\},
\end{equation}
where $|\supp\alpha|$ denotes cardinality. Measurements are chosen at random:
for an integer $M\ge 1$, let $z_1,\ldots,z_M\in Z$ with
$z_j=(\hat x_j,\theta_j)$ be independent samples drawn from a Borel
probability measure $\mu$ on $Z$ \eqref{eq:direction-space} satisfying
\begin{equation}\label{eq:law}
 \mathrm{vol}_Z:=\sigma_{\Sphere}\otimes\sigma_{\Sphere},\qquad
 \mu\ll\mathrm{vol}_Z,
\end{equation}
where $\sigma_{\Sphere}$ is the standard surface area measure on $\Sphere$.
Within a single pair $z_j$, $\hat x_j$ and $\theta_j$ need not be independent,
and $\mu$ need not have full support on $Z$; in particular, $\mu$ may be
concentrated on any positive-area Borel aperture $A\subset Z$ with
$\mathrm{vol}_Z(A)>0$. Setting $\mathbf z:=(z_1,\ldots,z_M)\in Z^M$, the
sampled far-field map is
\begin{equation}\label{eq:sampled-map}
 \F_{\BC,\mathbf z}:\Theta\longrightarrow\C^M,\qquad
 \F_{\BC,\mathbf z}(\alpha)
 :=\bigl(u_{\alpha,\BC}^\infty(z_1),\ldots,u_{\alpha,\BC}^\infty(z_M)\bigr).
\end{equation}

From the standpoint of formal determinacy, each complex scalar measurement
$u_{\alpha,\BC}^\infty(\hat x_j,\theta_j)\in\C$ provides two real scalar
components. Since $\C^M$ has real dimension $2M$, invariance of domain
gives the necessary bound $2M\ge d$ on $\Theta$ and $2M\ge s$ on each
$s$-dimensional stratum of $\Theta_s$. We derive sufficient sample counts
for injectivity, immersion, and inverse Lipschitz stability on compact sets.

\subsection{Related work}
\label{subsec:intro-background}
For sound-soft obstacles ($\BC=\Dir$), uniqueness from the full far-field
pattern on $Z$ follows from
Schiffer-type arguments (see \cite[Section~5.1]{ColtonKress2013},
\cite[Section~3]{ColtonKress2015}); for sound-hard obstacles ($\BC=\Neu$), it
was proved by Kirsch and Kress \cite{KirschKress1993}; and a unified
mixed-reciprocity proof covering both boundary conditions appears in
\cite[Theorem~3.1.1]{Potthast2001}. Recovery from isolated far-field samples was studied in
\cite{KressRundell1998}. For finitely many such samples, the dimension
obstruction discussed above rules out injectivity on unrestricted smooth
shape classes. A single incident wave with a full angular far-field pattern
provides a different type of reduced data.

At a fixed wavenumber, uniqueness results for finitely many incident fields
under a priori restrictions were obtained in \cite{ColtonSleeman1983}.
For sound-soft obstacles, a local uniqueness criterion based on the
Faber--Krahn inequality was established in \cite{Gintides2005}.
Uniqueness for a class of polygonal obstacles with at most two incident
waves was studied in \cite{ChengYamamoto2003}.
A single incident plane wave suffices for
sound-soft polyhedral scatterers \cite{AlessandriniRondi2005} and for
sound-hard obstacles formed by finitely many solid polygons or polyhedra
\cite{ElschnerYamamoto2006,LiuZou2006,ElschnerYamamoto2008}.
For partially coated polyhedra, the sufficient number of incident waves
depends on the boundary conditions and the dimension \cite{LiuZou2007}.
For a single incident point source, uniqueness was proved for sound-soft
balls and polyhedral scatterers in dimensions two and three \cite{HuLiu2014}.

Stability estimates for sound-soft and sound-hard polyhedral
scatterers were derived in \cite{Rondi2008} and
\cite{LiuPetriniRondiXiao2017}, respectively. The geometry of nodal and
generalized singular sets and its applications to inverse scattering were
studied in \cite{CaoDiaoLiuZou2020,CaoDiaoLiuZou2021}. For single-measurement
uniqueness under additional geometric hypotheses, see \cite{CaoDiaoLiuZou2022}.
For polygons with a nonzero constant impedance, single-pattern stability
was studied in \cite{DiaoLiuTao2024}. Stability results based on artificial test domains were obtained for generalized impedance polytopes
in \cite{DiaoLiuTao2026a} and for an admissible class of three-dimensional
polyhedral configurations in \cite[Theorem~1.2]{DiaoLiuTao2026b}.

Counterexamples to uniqueness from a single far-field pattern were
constructed in \cite[Theorems~1.4 and~1.5]{DiaoLiuTao2026b} for all three
classical boundary conditions. In every dimension $n\ge 2$, for either
Dirichlet or Neumann boundary conditions, the volume of a piecewise smooth
Lipschitz obstacle need not be determined even when its convex hull is known.
In dimensions two and three, even the convex hull need not be determined
under impedance boundary conditions. In particular, two distinct smooth
strictly convex obstacles can produce the same nonzero far-field pattern
under a common smooth spatial impedance for any prescribed incident plane
wave or point source.

Several analytic and stability tools from deterministic obstacle scattering
also enter our analysis. Real-analytic shape dependence for sound-soft obstacle
scattering was established in a multi-parameter boundary-integral framework in
\cite{DallaRivaLuzziniMusolino2022}. Joint
real analyticity of far-field patterns in the angular pair $(\hat x,\theta)$
was proved in \cite{GriesmaierHyvonenSeiskari2013}, and high-order shape Taylor
expansions for wave scattering were developed in \cite{BaoMaLaiLi2026}. Domain derivatives for the
Dirichlet and Neumann problems were studied in \cite{Kirsch1993} and
\cite{Potthast1996}, respectively. For the Robin derivative, see
\cite{Hettlich1995} and the correction in \cite{Hettlich1998}.
In two dimensions, boundary density results and criteria for density of
far-field patterns were obtained in \cite{ColtonKirsch1984}. For $C^1$ maps
defined on open subsets of a Banach space and restricted to finite-dimensional
subspaces, global injectivity paired with an injective differential yields
inverse Lipschitz stability on compact convex sets
\cite[Theorem~2.1]{Bourgeois2013}.

Early results on identifiability for finite-dimensional analytic parameter
manifolds were obtained in \cite{Sontag1996,Sontag2002}. A general theory
of identifiability from finitely many random measurements for analytic
inverse problems was established in \cite{APSS2026}, with applications to
inverse boundary value problems and inverse medium scattering.
Under suitable
analyticity and full-data injectivity assumptions, $2d+1$ random scalar
measurements suffice almost surely for uniform identifiability, while
$d+1$ suffice for a fixed target. For $s$-sparse parameters, the uniform
bound reduces to $2s+1$.

\subsection{Main results}
\label{subsec:intro-contributions}
In inverse obstacle scattering, the boundary on which the Dirichlet or
Neumann condition is imposed depends on the unknown shape parameters.
For the spherical-harmonic model \eqref{eq:intro-radius}--\eqref{eq:intro-domain},
the sufficient sample counts for almost sure injectivity on the entire
model class also yield inverse Lipschitz stability on compact subsets.
In the sparse case,
the estimate holds even for pairs of obstacles whose nonzero coefficients
have different supports.

Under Assumption~\ref{assumption:geometry}, fix $k>0$ and a known
boundary condition $\BC\in\{\Dir,\Neu\}$. In the probabilistic statements,
one measurement is one complex far-field value at a direction pair
$z_j=(\hat x_j,\theta_j)$. The $M$ pairs are independent with common
Borel law $\mu\ll\mathrm{vol}_Z$ as in \eqref{eq:law}.
The incident and observation directions within
each pair may be dependent. The absolute continuity assumption excludes
sampling at a single fixed incident direction, exact backscattering, and
deterministic angular grids (Section~\ref{sec:random}).

\begin{enumerate}
\item For either boundary condition, the scalar far-field pattern
$(\alpha,\hat x,\theta)\mapsto u_{\alpha,\BC}^\infty(\hat x,\theta)$
is jointly real analytic on $\Theta\times Z$, and
$\F_\BC\in C^1(\Theta;C(Z))$ (Theorem~\ref{theorem:analytic}).
These assertions hold even when $k^2$ is an interior Dirichlet or Neumann
eigenvalue of $-\Delta$ in $D_\alpha$. For earlier results on analytic
dependence on shape in the sound-soft case and on joint angular analyticity,
see \cite{DallaRivaLuzziniMusolino2022} and
\cite{GriesmaierHyvonenSeiskari2013}, respectively.

\item If $M\ge 2d+1$, then with probability one the same sample
$\mathbf z$ makes both $\F_{\Dir,\mathbf z}$ and $\F_{\Neu,\mathbf z}$
injective on $\Theta$ (Theorem~\ref{theorem:main}). The sampling law may
be supported on a restricted aperture of positive measure
(Corollary~\ref{corollary:aperture}). For each $\alpha^\dagger\in\Theta$
fixed independently of the samples, $M\ge d+1$ suffices almost surely
to distinguish $\alpha^\dagger$ from all other points of $\Theta$
(Corollary~\ref{corollary:target}).
Conversely,
injectivity on $\Theta$ requires $2M\ge d$ for any choice of direction
pairs (Proposition~\ref{proposition:lower-bound}).

\item Fix $1\le s\le d$. If $M\ge 2s+1$, then almost surely both
sampled maps are injective on $\Theta_s$ (Theorem~\ref{theorem:sparse}).
For a fixed $\alpha^\dagger\in\Theta_s$ independent of the samples,
$M\ge s+1$ suffices almost surely for uniqueness within $\Theta_s$
(Corollary~\ref{corollary:sparse-target}). In both fixed-target results,
the exceptional null set may depend on $\alpha^\dagger$.
The necessary bound for injectivity on $\Theta_s$ is $2M\ge s$
by \eqref{eq:lower-sparse}. These bounds are independent of the number $d$
of available spherical harmonics.

\item The differential $\mathrm d\F_\BC(\alpha)$ is injective at every
$\alpha\in\Theta$ (Corollary~\ref{corollary:full-linearized}).
In the sound-soft case, the differential of the angular map
$\alpha\mapsto u_{\alpha,\Dir}^\infty(\cdot,\theta)\in C(\Sphere;\C)$
is injective for any single fixed $\theta\in\Sphere$
(Proposition~\ref{proposition:soft-linearized}). In the sound-hard case,
if the far-field derivative associated with a real vector field
$V\in C_c^{1,\beta}(\R^3;\R^3)$ vanishes for every incident and observation
direction, then $V\cdot\nu_\alpha=0$ on $\partial D_\alpha$
(Proposition~\ref{proposition:hard-normal-linearized}).

For $M\ge 2d$, the sampled map is almost surely an immersion on $\Theta$
(Theorem~\ref{theorem:immersion}). For $M\ge 2s$, almost surely
$\mathrm d\F_{\BC,\mathbf z}(\alpha)$ is injective on $E_{I\cup J}$
for every pair of supports $I,J$ of size at most $s$ and every
$\alpha\in\Theta\cap E_{I\cap J}$
(Theorem~\ref{theorem:sparse-differential}).

\item If $M\ge 2d+1$, then with probability one, for every compact
$K\subset\Theta$ there is a constant $C=C_\BC(K,\mathbf z)>0$ such that
\[
 |\alpha_1-\alpha_2|
 \le C\,\norm{\F_{\BC,\mathbf z}(\alpha_1)
             -\F_{\BC,\mathbf z}(\alpha_2)}_{\ell^2}
 \qquad (\alpha_1,\alpha_2\in K).
\]
If $M\ge 2s+1$, then almost surely this estimate holds for every compact
$K\subset\Theta_s$ with $C=C_{\BC,s}(K,\mathbf z)>0$
(Theorems~\ref{theorem:compact-stability} and~\ref{theorem:sparse-stability}).
In each case the probability-one event is independent of $K$ and can be
chosen common to both boundary conditions. For fixed $\BC$, $K$, and
$\varepsilon\in(0,1)$, the estimate holds with probability at least
$1-\varepsilon$ with a deterministic constant that may depend on the
model, $k$, $\BC$, $M$, $\mu$, $K$, $\varepsilon$, and, in the sparse
case, $s$
(Corollaries~\ref{corollary:high-prob-stability}
and~\ref{corollary:sparse-high-prob}).
\end{enumerate}

The proof begins with the geometry of the radial parametrization in
Section~\ref{sec:model}. In Section~\ref{sec:analytic}, we use smooth radial
diffeomorphisms to pull the exterior problems back to a fixed reference
annulus. The exact exterior DtN operator on the outer sphere gives a
variational problem whose solution depends analytically on the shape
parameters and the incident direction
(Lemmas~\ref{lemma:deformation} and~\ref{lemma:analytic-solution}).
Green's representation on that sphere gives joint analyticity in
$(\alpha,\hat x,\theta)$. Classical uniqueness for full far-field data
then gives injectivity of $\F_\BC$ within each boundary class.

Section~\ref{sec:incidence} develops the dimension estimate used for both
uniqueness and immersion (Lemma~\ref{lemma:incidence}, cf.~\cite{APSS2026}).
A countable cover by compact semianalytic sets allows us to apply the
stratification results of \cite{BierstoneMilman1988} also when the parameter
manifold is noncompact. The estimate includes zero-dimensional manifolds.
For uniqueness, the parameters are pairs of distinct shapes. They form a
manifold of dimension $2d$ in Section~\ref{sec:random}. In
Section~\ref{sec:sparse}, we consider each ordered pair of supports $I,J$
separately. The coefficient pairs lie in $E_I\times E_J$, of dimension
$|I|+|J|\le 2s$.

The proof of linearized injectivity in Section~\ref{sec:linearized}
depends on the boundary condition. For a sound-soft obstacle, a nonzero
normal velocity and a vanishing far-field derivative would imply that
both Cauchy traces of the total field vanish on an open boundary patch,
contradicting unique continuation and the radiation condition.
For a sound-hard obstacle, mixed reciprocity yields completeness of the
total-field traces in $L^2(\partial D_\alpha;\C)$
(Lemma~\ref{lemma:trace-density}). We test the differentiated variational
identity with a cutoff equal to one near the support of the deformation.
The resulting identity allows us to apply trace completeness with only
$C^{1,\beta}$ regularity of the normal velocity.

Finally, Section~\ref{sec:stability} applies the incidence estimate to
unit tangent directions. On $\Theta$, the relevant parameter space is
$\Theta\times\mathbb S^{d-1}$, of dimension $2d-1$. For compact
$K\subset\Theta$, we obtain stability by applying
\cite[Theorem~2.1]{Bourgeois2013} on $\conv K\subset\Theta$.
For $K\subset\Theta_s$, the convex hull may contain nonsparse points.
If two sequences with supports $I$ and $J$ converge to a common limit,
that limit lies in $E_{I\cap J}$, while their normalized differences
belong to $E_{I\cup J}$. We therefore apply the incidence estimate on
$(\Theta\cap E_{I\cap J})\times\mathbb S(E_{I\cup J})$, whose dimension
is $|I|+|J|-1\le 2s-1$ for $I\cup J\ne\varnothing$. Injectivity of the
differential on $E_{I\cup J}$ at the common limit gives the required
estimate even when the supports differ.

\section{Spherical-harmonic geometric prior}\label{sec:model}
\paragraph{Notation.}
We use the notation of Subsection~\ref{subsec:intro-model}.
Depending on the argument, $|\cdot|$ denotes the Euclidean norm on
$\R^m$ ($m\ge1$), the modulus on $\C$, or the cardinality of a finite set.
$B_R:=\{x\in\R^3:|x|<R\}$ denotes the open ball of radius $R>0$ centered at the
origin, and $\norm{\cdot}_{\ell^2}$ denotes the Euclidean norm on $\C^M$
($M\ge1$). For Banach spaces $X,Y$, $\mathcal L(X,Y)$ denotes the space of bounded linear operators
with operator norm, and $\mathcal L(X):=\mathcal L(X,X)$. We denote by $C^{m,\beta}$ ($m\ge0$ an integer,
$0<\beta<1$) the standard H\"older spaces, by $C_c^{m,\beta}$ and $C_c^\infty$
the spaces of compactly supported $C^{m,\beta}$ and smooth functions, by
$\mathbf 1_E$ the indicator function of a set $E$, and by $H^s$ the
$L^2$-based Sobolev spaces. Unless otherwise indicated, $L^2$ and Sobolev
spaces are complex. We regard complex vector spaces as real spaces when
taking derivatives or computing dimensions.

\begin{assumption}\label{assumption:geometry}
Fix an integer $d\ge1$, a H\"older exponent $0<\beta<1$, a real function
$r_0\in C^{2,\beta}(\Sphere)$, a constant $r_*>0$ such that
$\min_{\Sphere}r_0>r_*$, and linearly independent real spherical harmonics
$Y_1,\ldots,Y_d\in C^\infty(\Sphere)$, with $r_\alpha$, $\Theta$,
$\partial D_\alpha$, and $D_\alpha$ defined by
\eqref{eq:intro-radius}--\eqref{eq:intro-domain}.
\end{assumption}

Since $\min_{\Sphere}r_0>r_*$, we have $0\in\Theta$. For any
$\alpha_1,\alpha_2\in\Theta$ and $t\in[0,1]$,
\begin{equation}\label{eq:theta-convex}
 r_{t\alpha_1+(1-t)\alpha_2}(\omega)
 =t r_{\alpha_1}(\omega)+(1-t)r_{\alpha_2}(\omega)
 >t r_*+(1-t)r_*=r_*
 \qquad(\omega\in\Sphere).
\end{equation}
Because
$\bigl|\min_{\Sphere}r_\alpha-\min_{\Sphere}r_{\widetilde\alpha}\bigr|
\le\sum_{j=1}^d|\alpha_j-\widetilde\alpha_j|\norm{Y_j}_{C(\Sphere)}$, the
function $\alpha\mapsto\min_{\Sphere}r_\alpha$ is continuous on $\R^d$, so
$\Theta$ is open; inequality \eqref{eq:theta-convex} and compactness of
$\Sphere$ imply that $\Theta$ is convex.

The next proposition establishes that every $D_\alpha$ ($\alpha\in\Theta$)
satisfies the geometric regularity and connectedness assumptions required by
scattering theory, and that $\alpha$ is uniquely determined by $D_\alpha$.

\begin{proposition}\label{proposition:geometry}
Under Assumption~\ref{assumption:geometry}, for every $\alpha\in\Theta$, the
set $D_\alpha$ is a bounded connected open domain containing the origin, its
exterior $\R^3\setminus\overline{D_\alpha}$ is connected, and
$\partial D_\alpha$ is a $C^{2,\beta}$ domain boundary. The map
\[
 X_\alpha:\Sphere\longrightarrow\partial D_\alpha,\qquad
 X_\alpha(\omega)=r_\alpha(\omega)\omega,
\]
is a $C^{2,\beta}$ embedding of $\Sphere$ onto $\partial D_\alpha$. Moreover,
$\alpha\mapsto r_\alpha$ is a real-analytic embedding of $\Theta$ into
$C^{2,\beta}(\Sphere)$, and for all $\alpha_1,\alpha_2\in\Theta$,
\begin{equation}\label{eq:parameter-injective}
 D_{\alpha_1}=D_{\alpha_2}\quad\Longrightarrow\quad\alpha_1=\alpha_2.
\end{equation}
\end{proposition}
\begin{proof}
Fix $\alpha\in\Theta$, set $R_\alpha:=\max_{\Sphere}r_\alpha$, and define
$g_\alpha\in C^{2,\beta}_{\mathrm{loc}}(\R^3\setminus\{0\})$ by
\[
 g_\alpha(x):=|x|-r_\alpha\!\left(\frac{x}{|x|}\right)
 \qquad(x\in\R^3\setminus\{0\}).
\]
Since $\min_{\Sphere}r_\alpha>r_*>0$, we have the explicit characterizations
\begin{align*}
 D_\alpha&=B_{r_*}\cup\{x\in\R^3\setminus\{0\}:g_\alpha(x)<0\},
 & B_{r_*}&\subset D_\alpha\subset B_{R_\alpha},\\
 \overline{D_\alpha}&=B_{r_*}\cup\{x\in\R^3\setminus\{0\}:g_\alpha(x)\le0\},
 & \partial D_\alpha&=\{x\in\R^3\setminus\{0\}:g_\alpha(x)=0\}=X_\alpha(\Sphere).
\end{align*}
In particular, $D_\alpha$ is open, bounded, and contains $0$. Because
$x\in D_\alpha$ implies $tx\in D_\alpha$ for all $t\in[0,1]$, $D_\alpha$ is
path-connected. For any $x\in\R^3\setminus\overline{D_\alpha}$ and any
$R>R_\alpha$, we have $|x|>r_\alpha(x/|x|)$, so the radial segment
$t\mapsto\bigl(1+t(R/|x|-1)\bigr)x$ ($t\in[0,1]$) remains in
$\R^3\setminus\overline{D_\alpha}$ and connects $x$ to the connected sphere
$\partial B_R$; thus $\R^3\setminus\overline{D_\alpha}$ is connected.

Because $x\mapsto r_\alpha(x/|x|)$ is positively homogeneous of degree zero,
the radial derivative $\partial_r:=(x/|x|)\cdot\nabla$ satisfies
$\partial_r g_\alpha(x)=1\ne0$ on $\R^3\setminus\{0\}$. Hence
$\nabla g_\alpha\ne0$ everywhere on $\partial D_\alpha=\{g_\alpha=0\}$, so by
the $C^{2,\beta}$ implicit function theorem $\partial D_\alpha$ is a
$C^{2,\beta}$ domain boundary with $D_\alpha$ lying locally on the side
$g_\alpha<0$.

For $X_\alpha(\omega)=r_\alpha(\omega)\omega$, positivity $r_\alpha>r_*>0$ gives
\[
 X_\alpha(\omega)=X_\alpha(\eta)
 \ \Longrightarrow\ |X_\alpha(\omega)|=|X_\alpha(\eta)|
 \ \Longrightarrow\ r_\alpha(\omega)=r_\alpha(\eta)
 \ \Longrightarrow\ \omega=\eta.
\]
For every tangent vector $v\in T_\omega\Sphere:=\{v\in\R^3:v\cdot\omega=0\}$,
orthogonality $v\perp\omega$ yields
\[
 \mathrm dX_\alpha(\omega)[v]=(\mathrm dr_\alpha(\omega)[v])\,\omega+r_\alpha(\omega)v,
 \qquad
 |\mathrm dX_\alpha(\omega)[v]|^2
 =|\mathrm dr_\alpha(\omega)[v]|^2+r_\alpha(\omega)^2|v|^2\ge r_*^2|v|^2.
\]
Thus $X_\alpha$ is a $C^{2,\beta}$ injective immersion of the compact sphere
$\Sphere$ onto $\partial D_\alpha$, hence a $C^{2,\beta}$ embedding. Since
$Y_1,\ldots,Y_d\in C^\infty(\Sphere)\subset C^{2,\beta}(\Sphere)$ are linearly
independent, the affine map $\alpha\mapsto r_\alpha$ is a real-analytic
embedding of $\Theta$ into $C^{2,\beta}(\Sphere)$. Finally, because $r_\alpha(\omega)=\sup\{t\ge0:t\omega\in D_\alpha\}$ for every
$\omega\in\Sphere$, we have
\begin{equation}\label{eq:parameter-injective-proof}
 D_{\alpha_1}=D_{\alpha_2}
 \ \Longrightarrow\ r_{\alpha_1}=r_{\alpha_2}
 \ \Longrightarrow\ \sum_{j=1}^d(\alpha_{1,j}-\alpha_{2,j})Y_j=0
 \ \Longrightarrow\ \alpha_1=\alpha_2,
\end{equation}
where the final implication in \eqref{eq:parameter-injective-proof} follows
from the linear independence of $Y_1,\ldots,Y_d$ in
Assumption~\ref{assumption:geometry}.
\end{proof}

\begin{remark}
The coefficients $\alpha\in\Theta$ give global coordinates on the
family of radial functions $r_\alpha$. The spherical harmonics of degrees
$0,\ldots,L$ span a space of dimension $(L+1)^2$, or $(L+1)^2-1$ if the
constant mode is omitted.
\end{remark}

Combined with the exterior well-posedness recalled in
Subsection~\ref{subsec:intro-model}, Proposition~\ref{proposition:geometry}
ensures that for every $\alpha\in\Theta$ and $\BC\in\{\Dir,\Neu\}$, the
scattering problems \eqref{eq:scattering-two}--\eqref{eq:sommerfeld} for
$D_\alpha$ are uniquely solvable for every $k>0$, so the far-field expansion
\eqref{eq:farfield} and the forward maps $\F_\BC:\Theta\to C(Z)$ in
\eqref{eq:full-map} and $\F_{\BC,\mathbf z}:\Theta\to\C^M$ in
\eqref{eq:sampled-map} are well defined on $\Theta$.

\section{Joint analyticity and global forward injectivity}\label{sec:analytic}
To analyze pointwise far-field measurements, we establish joint real
analyticity of $(\alpha,z)\mapsto u_{\alpha,\BC}^\infty(z)$ and continuous
Fr\'echet differentiability of $\F_\BC:\Theta\to C(Z)$.

\subsection{Fixed-domain formulation and joint scalar analyticity}\label{subsec:joint-analyticity}

For $R>0$, set $\Gamma_R:=\partial B_R$, let $\nu_y:=y/R$ be the outward unit
normal to $B_R$ at $y\in\Gamma_R$, and let $H^{1/2}(\Gamma_R)$ denote the
fractional Sobolev trace space on $\Gamma_R$ with continuous conjugate-linear
dual $H^{-1/2}(\Gamma_R)$ and sesquilinear pairing
$\langle\cdot,\cdot\rangle$ on $H^{-1/2}(\Gamma_R)\times H^{1/2}(\Gamma_R)$,
linear in the first entry. Denote by
\begin{equation}\label{eq:dtn}
 T_k:H^{1/2}(\Gamma_R)\longrightarrow H^{-1/2}(\Gamma_R)
\end{equation}
the exact exterior Dirichlet-to-Neumann (DtN) map: if
$w\in H^1_{\mathrm{loc}}(\R^3\setminus\overline{B_R})$ is the unique radiating
(outgoing, decaying) Helmholtz solution of $(\Delta+k^2)w=0$ in
$\R^3\setminus\overline{B_R}$ with Dirichlet trace $f\in H^{1/2}(\Gamma_R)$,
then $T_kf=\partial_rw|_{\Gamma_R}\in H^{-1/2}(\Gamma_R)$.
For any $C^1$ vector field $F:\R^3\to\R^3$, denote by
$\mathrm DF(x)\in\R^{3\times3}$ its spatial Jacobian matrix, equip
$\R^{3\times3}$ with the Euclidean operator norm
$\norm{M}_{\mathrm{op}}:=\sup_{|v|=1}|Mv|$, and set
$\norm{\mathrm DF}_{L^\infty(\R^3)}:=\sup_{x\in\R^3}\norm{\mathrm DF(x)}_{\mathrm{op}}$.

We first construct a local family of $C^\infty$ radial diffeomorphisms,
depending real analytically (in fact linearly) on the parameter perturbation,
that maps a fixed reference obstacle onto nearby admissible obstacles while
fixing an outer sphere $\Gamma_R$.

\begin{lemma}\label{lemma:deformation}
Under Assumption~\ref{assumption:geometry}, fix $\alpha^0\in\Theta$. There
exist an open neighborhood $U$ of $0$ in $\R^d$ with $\alpha^0+U\subset\Theta$,
a radius $R>0$ such that $\overline{D_{\alpha^0+h}}\subset B_R$ for all
$h\in U$, and a family of $C^\infty$ global diffeomorphisms
\[
 \Phi_h:\R^3\longrightarrow\R^3\qquad(h\in U),
\]
such that (writing $I$ for the identity map on $\R^3$) $\Phi_0=I$,
$\supp(\Phi_h-I)\subset B_R\setminus\{0\}$ (in particular $\Phi_h=I$ in a
neighborhood of $\Gamma_R$ and on $\R^3\setminus B_R$),
\begin{equation}\label{eq:deformation-domains}
 \Phi_h(D_{\alpha^0})=D_{\alpha^0+h},\qquad
 \Phi_h(B_R)=B_R,\qquad
 \Phi_h(B_R\setminus\overline{D_{\alpha^0}})=B_R\setminus\overline{D_{\alpha^0+h}},
\end{equation}
and $h\mapsto\Phi_h-I$ is linear (hence real analytic) into $C^m(\R^3;\R^3)$
for every integer $m\ge0$ (in particular into $C^{2,\beta}(\R^3;\R^3)$).
\end{lemma}
\begin{proof}
Choose $R>\max_{\Sphere}r_{\alpha^0}$. Since
$0<r_*<\min_{\Sphere}r_{\alpha^0}\le\max_{\Sphere}r_{\alpha^0}<R$, choose a
cutoff $\chi\in C_c^\infty((0,R))$ with $\chi=1$ on
$[\min_{\Sphere}r_{\alpha^0},\max_{\Sphere}r_{\alpha^0}]$ and
$\supp\chi\subset[a,b]\subset(0,R)$ for some $0<a<b<R$. Define the smooth
compactly supported vector fields
\begin{equation}\label{eq:deformation-fields}
 V_j(x)=\chi(|x|)Y_j(x/|x|)\frac{x}{|x|}\quad (x\ne0),
 \qquad V_j(0)=0 \qquad(j=1,\ldots,d),
\end{equation}
and for $h=(h_1,\ldots,h_d)\in\R^d$ set
\begin{equation}\label{eq:deformation-map}
 V_h=\sum_{j=1}^d h_jV_j,\qquad \Phi_h=I+V_h.
\end{equation} Choose an open neighborhood
$U\subset\R^d$ of $0$ such that for all $h\in U$,
\[
 \alpha^0+h\in\Theta,\qquad
 \max_{\Sphere}r_{\alpha^0+h}<R,\qquad
 \norm{\mathrm DV_h}_{L^\infty(\R^3)}
 \le\sum_{j=1}^d|h_j|\,\norm{\mathrm DV_j}_{L^\infty(\R^3)}<1.
\]
For any $x,y\in\R^3$, the fundamental theorem of calculus gives
\[
 |V_h(x)-V_h(y)|
 =\left|\int_0^1 \mathrm DV_h\bigl(y+t(x-y)\bigr)(x-y)\dd t\right|
 \le\norm{\mathrm DV_h}_{L^\infty(\R^3)}|x-y|,
\]
and therefore
\[
 |\Phi_h(x)-\Phi_h(y)|
 \ge\bigl(1-\norm{\mathrm DV_h}_{L^\infty(\R^3)}\bigr)|x-y|.
\]
Thus $\Phi_h$ is injective. For each $y\in\R^3$, the map
$x\mapsto y-V_h(x)$ is a strict contraction on $\R^3$ with contraction factor
$\norm{\mathrm DV_h}_{L^\infty(\R^3)}<1$, so the Banach fixed-point theorem
yields a unique $x\in\R^3$ with $\Phi_h(x)=y$; hence $\Phi_h$ is bijective.
Moreover, since $\norm{\mathrm DV_h(x)}_{\mathrm{op}}<1$, the Jacobian matrix
$\mathrm D\Phi_h(x)=I_3+\mathrm DV_h(x)$ (with $I_3$ the $3\times3$ identity
matrix) is invertible at every $x\in\R^3$ by Neumann series. The inverse
function theorem therefore shows that $\Phi_h:\R^3\to\R^3$ is a $C^\infty$
global diffeomorphism.

By $\supp\chi\subset[a,b]\subset(0,R)$, we have $\Phi_h(x)=x$ whenever
$|x|\notin[a,b]$, so $\supp(\Phi_h-I)\subset B_R\setminus\{0\}$ and $\Phi_h=I$
near $\Gamma_R$ and outside $B_b$. On $\partial D_{\alpha^0}$, $\chi(r_{\alpha^0}(\omega))=1$ gives
\begin{equation}\label{eq:deformation-boundary}
 \Phi_h(X_{\alpha^0}(\omega))
 =X_{\alpha^0}(\omega)+\sum_{j=1}^dh_jY_j(\omega)\omega
 =X_{\alpha^0+h}(\omega)
 \qquad(\omega\in\Sphere),
\end{equation}
so $\Phi_h(\partial D_{\alpha^0})=\partial D_{\alpha^0+h}$ by
Proposition~\ref{proposition:geometry}. Because $\Phi_h$ is a homeomorphism equal to $I$ on
$\R^3\setminus B_b\supset\R^3\setminus B_R$, $\Phi_h$ maps the unbounded
connected components $\R^3\setminus\overline{D_{\alpha^0}}$ and
$\R^3\setminus\overline{B_R}$ onto $\R^3\setminus\overline{D_{\alpha^0+h}}$
and $\R^3\setminus\overline{B_R}$, respectively, and therefore maps their
bounded complements onto one another, proving \eqref{eq:deformation-domains}. Finally, \eqref{eq:deformation-map} gives
linear, hence real-analytic, dependence of $\Phi_h-I$ on $h$ in
$C^m(\R^3;\R^3)$ for every $m\ge0$.
\end{proof}

We next pull both exterior boundary-value problems back to the fixed reference
domain $\Omega_0:=B_R\setminus\overline{D_{\alpha^0}}$ via
\eqref{eq:deformation-map} and establish joint real-analytic dependence in a
fixed Sobolev space.

\begin{lemma}\label{lemma:analytic-solution}
Under Assumption~\ref{assumption:geometry}, fix $k>0$ and $\alpha^0\in\Theta$,
and let $U,R,\Phi_h$ be as in Lemma~\ref{lemma:deformation}. Set
$\Omega_0:=B_R\setminus\overline{D_{\alpha^0}}$. After shrinking $U$ if
necessary, the pullback
\[
 v_{h,\theta,\BC}:=u_{\alpha^0+h,\BC}(\Phi_h(\cdot),\theta)
\]
depends jointly real analytically on $(h,\theta)\in U\times\Sphere$ as an
$H^1(\Omega_0)$-valued map, for both $\BC=\Dir$ and $\BC=\Neu$.
\end{lemma}
\begin{proof}
Set $J_h:=\mathrm D\Phi_h=I_3+\mathrm DV_h$, $q_h:=\det J_h$, and
\begin{equation}\label{eq:Ah}
 A_h:=q_hJ_h^{-1}J_h^{-T}.
\end{equation}
Since $\norm{\mathrm DV_h}_{L^\infty(\R^3)}<1$ for $h\in U$, $I_3+t\mathrm DV_h$
is invertible for all $t\in[0,1]$, so by continuity of
$t\mapsto\det(I_3+t\mathrm DV_h(x))$ from $t=0$ (where $\det I_3=1$) we have
$q_h>0$ on $\Omega_0$. By affine
dependence of $J_h$ on $h$, Neumann-series inversion in the Banach algebra
$L^\infty(\Omega_0;\R^{3\times3})$ (equipped with $\norm{\cdot}_{\mathrm{op}}$),
and polynomial dependence of the determinant, the map
\[
 h\longmapsto(A_h,q_h)\in
 L^\infty(\Omega_0;\R^{3\times3})\times L^\infty(\Omega_0;\R)
\]
is real analytic on $U$.

Let $\Gamma_0:=\partial D_{\alpha^0}$ and let $\gamma_0,\gamma_R$ denote the
trace operators on $\Gamma_0,\Gamma_R$, respectively. Equip $H^1(\Omega_0)$
with the standard norm
$\norm{v}_{H^1(\Omega_0)}^2:=\norm{\nabla v}_{L^2(\Omega_0)}^2+\norm{v}_{L^2(\Omega_0)}^2$,
define the closed subspaces
\begin{equation}\label{eq:variational-spaces}
 V_\Dir:=\{v\in H^1(\Omega_0):\gamma_0v=0\},\qquad
 V_\Neu:=H^1(\Omega_0),
\end{equation}
and write $V_\BC^*$ for the continuous conjugate-linear dual of $V_\BC$. For
any $h\in U$ and $\theta\in\Sphere$, put
$\Omega_h:=B_R\setminus\overline{D_{\alpha^0+h}}=\Phi_h(\Omega_0)$ and
$u:=u_{\alpha^0+h,\BC}(\cdot,\theta)$. Because $\overline{D_{\alpha^0+h}}\subset B_R$,
the scattered field $u^s_{\alpha^0+h,\BC}(\cdot,\theta)=u-u^i(\cdot,\theta)$
is radiating outside $B_R$, so $u$ satisfies the exact transparent boundary
condition
\begin{equation}\label{eq:transparent}
 \partial_r u-T_k\gamma_Ru=g_\theta,
 \qquad
 g_\theta:=\partial_ru^i(\cdot,\theta)-T_k\gamma_Ru^i(\cdot,\theta)
 \quad\text{on }\Gamma_R.
\end{equation}
For any $w\in V_\BC$, set $\widetilde w:=w\circ\Phi_h^{-1}\in H^1(\Omega_h)$.
Multiplying $(\Delta+k^2)u=0$ by $\overline{\widetilde w}$, integrating by
parts on $\Omega_h$, and using \eqref{eq:boundary-two} on
$\partial D_{\alpha^0+h}$ (where either $\widetilde w=0$ for $\BC=\Dir$ or
$\partial_{\nu_{\alpha^0+h}}u=0$ for $\BC=\Neu$) together with
\eqref{eq:transparent} on $\Gamma_R$ gives
\[
 \int_{\Omega_h}\bigl(\nabla_y u\cdot\nabla_y\overline{\widetilde w}
   -k^2u\overline{\widetilde w}\bigr)\dd y
 -\langle T_k\gamma_Ru,\gamma_R\widetilde w\rangle
 =\langle g_\theta,\gamma_R\widetilde w\rangle.
\]
Changing variables $y=\Phi_h(x)$ with $\dd y=q_h(x)\dd x$,
$(\nabla_y u)\circ\Phi_h=J_h^{-T}\nabla_x v_{h,\theta,\BC}$,
$(\nabla_y\overline{\widetilde w})\circ\Phi_h=J_h^{-T}\nabla_x\overline w$,
and $\Phi_h=I$ near $\Gamma_R$ shows that $v=v_{h,\theta,\BC}\in V_\BC$
satisfies the variational equation
\begin{equation}\label{eq:variational}
 a_h(v,w)=\ell_\theta(w)\qquad(w\in V_\BC),
\end{equation}
where
\begin{align}
 a_h(v,w)
 &:=\int_{\Omega_0}\bigl(A_h\nabla v\cdot\nabla\overline w
        -k^2q_hv\overline w\bigr)\dd x
   -\langle T_k\gamma_Rv,\gamma_Rw\rangle,             \label{eq:form}\\
 \ell_\theta(w)
 &:=\langle g_\theta,\gamma_Rw\rangle.                 \label{eq:rhs}
\end{align}
Define $\mathcal A_{h,\BC}\in\mathcal L(V_\BC,V_\BC^*)$ by
$(\mathcal A_{h,\BC}v)(w):=a_h(v,w)$. Since $(A_h,q_h)\mapsto\mathcal A_{h,\BC}$
is continuous real-affine into $\mathcal L(V_\BC,V_\BC^*)$, the map
$h\mapsto\mathcal A_{h,\BC}$ is real analytic on $U$.

To prove invertibility of $\mathcal A_{0,\BC}$, expand functions on $\Gamma_R$
in an $L^2(\Gamma_R)$-orthonormal spherical-harmonic basis $\{Y_{\ell m}\}$
($\ell\ge0$, $-\ell\le m\le\ell$), with the equivalent spectral norm
$\norm{f}_{H^{1/2}(\Gamma_R)}^2\asymp\sum_{\ell,m}(1+\ell)|f_{\ell m}|^2$
for $f=\sum_{\ell,m}f_{\ell m}Y_{\ell m}$. Let $h_\ell^{(1)}$ denote the spherical Hankel function of the first kind of order
$\ell$, and let $(h_\ell^{(1)})'$ denote its derivative with respect to its
scalar argument; then the eigenvalues $\lambda_\ell$ of $T_k$ satisfy
\begin{equation}\label{eq:dtn-eigenvalues}
 \begin{gathered}
 T_kY_{\ell m}=\lambda_\ell Y_{\ell m},\qquad
 \lambda_\ell=k\frac{(h_\ell^{(1)})'(kR)}{h_\ell^{(1)}(kR)},\\
 -\frac{\ell+1}{R}\le\operatorname{Re}\lambda_\ell\le-\frac{1}{R}<0,\qquad
 0<\operatorname{Im}\lambda_\ell\le k,\qquad
 |\lambda_\ell|\le(R^{-1}+k)(1+\ell).
 \end{gathered}
\end{equation}
The eigenvalue formula and bounds in \eqref{eq:dtn-eigenvalues} follow upon
dividing \cite[Theorem~2.6.1]{Nedelec2001} by
$R$; compare also \cite[Section~2, equations~(2.6), (2.14), (2.21)--(2.22)]{ShenWang2007},
where the exterior boundary condition is written with the opposite sign
convention $\partial_r+T=0$ (so $T=-T_k$). By \eqref{eq:dtn-eigenvalues} and
the spectral $H^{1/2}(\Gamma_R)$ norm equivalence, $T_k\in\mathcal L(H^{1/2}(\Gamma_R),H^{-1/2}(\Gamma_R))$
is bounded and, for every $f=\sum_{\ell,m}f_{\ell m}Y_{\ell m}\in H^{1/2}(\Gamma_R)$,
\[
 \operatorname{Re}\langle T_kf,f\rangle
 =\sum_{\ell,m}(\operatorname{Re}\lambda_\ell)|f_{\ell m}|^2\le0,
\]
with absolute convergence. Since $A_0=I_3$ and $q_0=1$, we obtain the G\aa rding
inequality
\begin{equation}\label{eq:garding}
 \operatorname{Re}a_0(v,v)+(k^2+1)\norm{v}_{L^2(\Omega_0)}^2
 =\norm{v}_{H^1(\Omega_0)}^2-\operatorname{Re}\langle T_k\gamma_Rv,\gamma_Rv\rangle
 \ge\norm{v}_{H^1(\Omega_0)}^2
 \qquad(v\in V_\BC).
\end{equation}
Define the mass operator $\mathcal M_\BC\in\mathcal L(V_\BC,V_\BC^*)$ by
$(\mathcal M_\BC v)(w):=(k^2+1)\int_{\Omega_0}v\overline w\dd x$. The shifted
operator $\mathcal A_{0,\BC}+\mathcal M_\BC$ is bounded and coercive by
\eqref{eq:garding}, hence an isomorphism by the Lax--Milgram lemma. By the
Rellich--Kondrachov theorem on the bounded $C^{2,\beta}$ domain $\Omega_0$,
the embedding $V_\BC\hookrightarrow L^2(\Omega_0)$ is compact, so
$\mathcal M_\BC$ is compact and
$\mathcal A_{0,\BC}=(\mathcal A_{0,\BC}+\mathcal M_\BC)-\mathcal M_\BC$ is
Fredholm of index zero.

Suppose $\mathcal A_{0,\BC}v=0$ for some $v\in V_\BC$, and set
$f:=\gamma_Rv=\sum_{\ell,m}f_{\ell m}Y_{\ell m}\in H^{1/2}(\Gamma_R)$. From
\eqref{eq:form} and \eqref{eq:dtn-eigenvalues},
\[
 0=-\operatorname{Im}a_0(v,v)
   =\operatorname{Im}\langle T_kf,f\rangle
   =\sum_{\ell,m}(\operatorname{Im}\lambda_\ell)|f_{\ell m}|^2
 \quad\Longrightarrow\quad f=0.
\]
Define the zero extension $\widetilde v(x):=v(x)$ for $x\in\Omega_0$ and
$\widetilde v(x):=0$ for $x\in\R^3\setminus\overline{B_R}$. Since
$\gamma_Rv=f=0$, we have
$\widetilde v\in H^1_{\mathrm{loc}}(\R^3\setminus\overline{D_{\alpha^0}})$ with
$\nabla\widetilde v=(\nabla v)\mathbf 1_{\Omega_0}$. For any $\varphi\in C_c^\infty(\R^3\setminus\overline{D_{\alpha^0}})$, the
restriction $w:=\overline\varphi|_{\Omega_0}$ vanishes near $\Gamma_0$, so
$w\in V_\Dir\subset V_\BC$ for both $\BC\in\{\Dir,\Neu\}$, and hence
\[
 \int_{\R^3\setminus\overline{D_{\alpha^0}}}
   \bigl(\nabla\widetilde v\cdot\nabla\varphi-k^2\widetilde v\varphi\bigr)\dd x
 =\int_{\Omega_0}\bigl(\nabla v\cdot\nabla\overline w-k^2v\overline w\bigr)\dd x
 =a_0(v,w)+\langle T_kf,\gamma_Rw\rangle=0.
\]
Thus $(\Delta+k^2)\widetilde v=0$ distributionally in
$\R^3\setminus\overline{D_{\alpha^0}}$. By interior elliptic regularity
\cite[Theorem~4.16]{McLean2000} and Sobolev embedding,
$\widetilde v\in C^\infty(\R^3\setminus\overline{D_{\alpha^0}})$; by interior
analyticity of classical Helmholtz solutions \cite[Chapter~2]{ColtonKress2013},
$\widetilde v$ is real analytic on the connected exterior
$\R^3\setminus\overline{D_{\alpha^0}}$ and vanishes on
$\R^3\setminus\overline{B_R}$, so $\widetilde v\equiv0$ and $v=0$. Therefore
$\ker\mathcal A_{0,\BC}=\{0\}$, and the Fredholm index zero implies that
$\mathcal A_{0,\BC}:V_\BC\to V_\BC^*$ is an isomorphism.

Setting $\mathcal R_h:=\mathcal A_{0,\BC}^{-1}(\mathcal A_{h,\BC}-\mathcal A_{0,\BC})\in\mathcal L(V_\BC)$
and shrinking $U$ so that $\norm{\mathcal R_h}_{\mathcal L(V_\BC)}<1$ for all
$h\in U$, we obtain the convergent Neumann series
\[
 \mathcal A_{h,\BC}^{-1}=(I_{V_\BC}+\mathcal R_h)^{-1}\mathcal A_{0,\BC}^{-1}
 =\sum_{n=0}^\infty(-1)^n\mathcal R_h^n\mathcal A_{0,\BC}^{-1}
 \in\mathcal L(V_\BC^*,V_\BC),
\]
where $I_{V_\BC}$ is the identity on $V_\BC$. Thus
$h\mapsto\mathcal A_{h,\BC}^{-1}\in\mathcal L(V_\BC^*,V_\BC)$ is real analytic
on $U$, and \eqref{eq:variational} uniquely characterizes $v_{h,\theta,\BC}$ as
$v_{h,\theta,\BC}=\mathcal A_{h,\BC}^{-1}\ell_\theta$.

Finally, on $\Gamma_R$ the exponential series
\[
 u^i(y,\theta)=\sum_{n=0}^\infty\frac{(ik)^n}{n!}(y\cdot\theta)^n,\qquad
 \partial_ru^i(y,\theta)
 =ik\left(\frac{y}{R}\cdot\theta\right)\sum_{n=0}^\infty\frac{(ik)^n}{n!}(y\cdot\theta)^n
\]
converge absolutely in $C^1(\Gamma_R)\hookrightarrow H^{1/2}(\Gamma_R)$ and
$C(\Gamma_R)\hookrightarrow H^{-1/2}(\Gamma_R)$, respectively, uniformly for
bounded $\theta\in\R^3$. Restricting to $\Sphere\subset\R^3$ and using
boundedness of $T_k$ and $\gamma_R$ shows that $\theta\mapsto g_\theta\in H^{-1/2}(\Gamma_R)$
and $\theta\mapsto\ell_\theta\in V_\BC^*$ are real analytic on $\Sphere$. By
continuity of bilinear operator evaluation,
$(h,\theta)\mapsto v_{h,\theta,\BC}=\mathcal A_{h,\BC}^{-1}\ell_\theta$ is
jointly real analytic from $U\times\Sphere$ into $V_\BC\hookrightarrow H^1(\Omega_0)$.
\end{proof}

Since $\Gamma_R$ is independent of $h$, Green's representation on
$\Gamma_R$ and the analytic dependence of the Sobolev solution imply
joint real analyticity of the scalar far-field pattern and
continuous Fr\'echet differentiability into $C(Z)$.

\begin{theorem}\label{theorem:analytic}
Under Assumption~\ref{assumption:geometry}, for each fixed $k>0$ and each
$\BC\in\{\Dir,\Neu\}$, the scalar far-field map
\begin{equation}\label{eq:joint-analytic}
 \Theta\times Z\ni(\alpha,z)\longmapsto u_{\alpha,\BC}^\infty(z)\in\C
\end{equation}
is real analytic. In particular, all partial derivatives of
$(\alpha,z)\mapsto u_{\alpha,\BC}^\infty(z)$ with respect to $\alpha$ are
jointly continuous on $\Theta\times Z$, and the complete far-field map
$\F_\BC$ satisfies
\begin{equation}\label{eq:full-map-derivative}
 \F_\BC\in C^1(\Theta;C(Z)),\qquad
 \bigl(\mathrm d\F_\BC(\alpha)[h]\bigr)(z)
 =\mathrm d_\alpha u_{\alpha,\BC}^\infty(z)[h]
 \qquad(\alpha\in\Theta,\ h\in\R^d,\ z\in Z),
\end{equation}
where $\mathrm d_\alpha u_{\alpha,\BC}^\infty(z)\in\mathcal L(\R^d,\C)$
denotes the partial differential of $\widetilde\alpha\mapsto
u_{\widetilde\alpha,\BC}^\infty(z)$ evaluated at $\widetilde\alpha=\alpha$.
\end{theorem}
\begin{proof}
Fix $\alpha^0\in\Theta$, and let $U,R,\Phi_h$ and $v_{h,\theta,\BC}$ be as in
Lemmas~\ref{lemma:deformation} and~\ref{lemma:analytic-solution}. Because
$\Phi_h=I$ near $\Gamma_R$ and $\overline{D_{\alpha^0+h}}\subset B_R$, the
scattered field $u^s_{\alpha^0+h,\BC}(\cdot,\theta)$ is smooth near
$\Gamma_R$, has Dirichlet trace
\[
 f_{h,\theta,\BC}:=\gamma_Rv_{h,\theta,\BC}-\gamma_Ru^i(\cdot,\theta)
 \in H^{1/2}(\Gamma_R),
\]
and has exterior radial derivative $T_kf_{h,\theta,\BC}\in H^{-1/2}(\Gamma_R)$.
By Lemma~\ref{lemma:analytic-solution} and boundedness of $\gamma_R$ and $T_k$,
both $(h,\theta)\mapsto f_{h,\theta,\BC}\in H^{1/2}(\Gamma_R)$ and
$(h,\theta)\mapsto T_kf_{h,\theta,\BC}\in H^{-1/2}(\Gamma_R)$ are jointly real
analytic on $U\times\Sphere$.

For each $\hat x\in\Sphere$, define the smooth kernel functions on $\Gamma_R$ by
\[
 \phi_{\hat x}(y):=e^{ik\hat x\cdot y},\qquad
 \psi_{\hat x}(y):=\partial_{\nu_y}e^{-ik\hat x\cdot y}
 =-ik(\hat x\cdot\nu_y)e^{-ik\hat x\cdot y}
 \qquad(y\in\Gamma_R).
\]
By Green's far-field representation for radiating Helmholtz solutions outside
$B_R$ \cite[Chapter~2]{ColtonKress2013} (using the sesquilinear pairing
$\langle T_kf_{h,\theta,\BC},\phi_{\hat x}\rangle
=\int_{\Gamma_R}(T_kf_{h,\theta,\BC})(y)\overline{\phi_{\hat x}(y)}\dd s(y)$),
\begin{equation}\label{eq:farfield-sphere}
 u_{\alpha^0+h,\BC}^\infty(\hat x,\theta)
 =\frac{1}{4\pi}\left[
   \int_{\Gamma_R}f_{h,\theta,\BC}(y)\,\psi_{\hat x}(y)\dd s(y)
   -\langle T_kf_{h,\theta,\BC},\phi_{\hat x}\rangle
 \right].
\end{equation}
The power-series expansions of $e^{\pm ik\hat x\cdot y}$ show that
$\hat x\mapsto\psi_{\hat x}\in L^2(\Gamma_R)$ and
$\hat x\mapsto\phi_{\hat x}\in H^{1/2}(\Gamma_R)$ are real analytic on
$\Sphere$. The first term on the right-hand side of \eqref{eq:farfield-sphere}
is continuous $\C$-bilinear and the second is continuous sesquilinear; both
are continuous $\R$-bilinear in their arguments. Hence the right-hand side of
\eqref{eq:farfield-sphere} is jointly real analytic in
$(h,\hat x,\theta)\in U\times\Sphere\times\Sphere$. Since $\alpha^0\in\Theta$
was arbitrary, \eqref{eq:joint-analytic} is real analytic on $\Theta\times Z$.

To prove \eqref{eq:full-map-derivative}, fix $\alpha\in\Theta$ and choose
$\delta>0$ such that the closed ball
$\overline{B_\delta(\alpha)}:=\{\widetilde\alpha\in\R^d:|\widetilde\alpha-\alpha|\le\delta\}$
lies in $\Theta$. For $|h|<\delta$ and every $z\in Z$, the fundamental theorem
of calculus gives
\[
 u_{\alpha+h,\BC}^\infty(z)-u_{\alpha,\BC}^\infty(z)
 -\mathrm d_\alpha u_{\alpha,\BC}^\infty(z)[h]
 =\int_0^1\bigl(\mathrm d_\alpha u_{\alpha+th,\BC}^\infty(z)
   -\mathrm d_\alpha u_{\alpha,\BC}^\infty(z)\bigr)[h]\dd t.
\]
Taking the supremum over $z\in Z$ yields
\begin{align*}
 &\norm{\F_\BC(\alpha+h)-\F_\BC(\alpha)
   -\mathrm d_\alpha u_{\alpha,\BC}^\infty(\cdot)[h]}_{C(Z)}\\
 &\qquad\le |h|\sup_{\substack{t\in[0,1]\\ z\in Z}}
 \norm{\mathrm d_\alpha u_{\alpha+th,\BC}^\infty(z)
   -\mathrm d_\alpha u_{\alpha,\BC}^\infty(z)}
 _{\mathcal L(\R^d,\C)}=o(|h|)
 \qquad(h\to0),
\end{align*}
by uniform continuity of $(\widetilde\alpha,z)\mapsto
\mathrm d_\alpha u_{\widetilde\alpha,\BC}^\infty(z)$ on the compact set
$\overline{B_\delta(\alpha)}\times Z$. Similarly, for
$\alpha_1,\alpha_2\in\overline{B_\delta(\alpha)}$,
\begin{align*}
 \norm{\mathrm d\F_\BC(\alpha_1)-\mathrm d\F_\BC(\alpha_2)}_{\mathcal L(\R^d,C(Z))}
 &=\sup_{z\in Z}\norm{\mathrm d_\alpha u_{\alpha_1,\BC}^\infty(z)
   -\mathrm d_\alpha u_{\alpha_2,\BC}^\infty(z)}_{\mathcal L(\R^d,\C)}\\
 &\longrightarrow0\qquad(\alpha_1\to\alpha_2),
\end{align*}
proving $\F_\BC\in C^1(\Theta;C(Z))$ and \eqref{eq:full-map-derivative}.
\end{proof}

\begin{remark}
For analytic dependence on shape and Dirichlet data, see
\cite[Theorem~4.5]{DallaRivaLuzziniMusolino2022}. For joint angular
analyticity, see \cite{GriesmaierHyvonenSeiskari2013}. Formula
\eqref{eq:farfield-sphere} gives joint analyticity in the shape and both
directions for either boundary condition.
\end{remark}

\subsection{Global injectivity of the far-field map}\label{subsec:full-uniqueness}

\begin{corollary}\label{corollary:full-injectivity}
Under Assumption~\ref{assumption:geometry}, for each fixed $k>0$, each
$\BC\in\{\Dir,\Neu\}$, and all $\alpha_1,\alpha_2\in\Theta$,
\begin{equation}\label{eq:full-injectivity}
 \begin{aligned}
 \F_\BC(\alpha_1)=\F_\BC(\alpha_2)
 &\ \Longrightarrow\ D_{\alpha_1}=D_{\alpha_2}
 \ \Longrightarrow\ \alpha_1=\alpha_2,\\
 \alpha_1\ne\alpha_2
 &\ \Longrightarrow\ u_{\alpha_1,\BC}^\infty-u_{\alpha_2,\BC}^\infty
 \not\equiv0\quad\text{on }Z.
 \end{aligned}
\end{equation}
\end{corollary}
\begin{proof}
By Proposition~\ref{proposition:geometry}, every $D_\alpha$ ($\alpha\in\Theta$)
is a bounded $C^{2,\beta}$ domain with connected exterior
$\R^3\setminus\overline{D_\alpha}$, and therefore satisfies the geometric
hypotheses of classical fixed-frequency full-data obstacle uniqueness: for
$\BC=\Dir$, see \cite[Section~5.1]{ColtonKress2013} and
\cite[Section~3]{ColtonKress2015}; for $\BC=\Neu$, see \cite{KirschKress1993};
and for a unified mixed-reciprocity proof covering both boundary conditions,
see \cite[Theorem~3.1.1]{Potthast2001}. Hence $\F_\BC(\alpha_1)=\F_\BC(\alpha_2)$
implies $D_{\alpha_1}=D_{\alpha_2}$. Applying \eqref{eq:parameter-injective}
from Proposition~\ref{proposition:geometry} yields $\alpha_1=\alpha_2$, and
taking the contrapositive gives the second line of \eqref{eq:full-injectivity}.
\end{proof}

\section{Dimension estimates for analytic incidence sets}\label{sec:incidence}
We use the stratification results of \cite{BierstoneMilman1988} to estimate
the dimension of the set of samples for which an analytic function vanishes
at all measurement points for some parameter. The argument is local in the
parameter manifold, which may be noncompact or zero-dimensional
(cf.~\cite{APSS2026}).

Throughout this section, all manifolds are Hausdorff and second-countable, and
we adopt the convention $\dim\varnothing=-\infty$. We recall the following
standard zero-set fact: if $N$ is a connected $q$-dimensional real-analytic
manifold with $q\ge1$ and $f:N\to\C$ is real analytic with $f\not\equiv0$, then
\begin{equation}\label{eq:analytic-zero-set}
 f^{-1}(0)=\{(\operatorname{Re}f)^2+(\operatorname{Im}f)^2=0\},\qquad
 \dim f^{-1}(0)\le q-1.
\end{equation}
Indeed, $f^{-1}(0)$ is closed and semianalytic in $N$
\cite[Definition~2.1]{BierstoneMilman1988}; by the analytic stratification
theorem \cite[Corollary~2.11 and Remark~2.12]{BierstoneMilman1988},
$f^{-1}(0)$ is a union of connected real-analytic submanifolds, and by the
real-analytic identity principle on the connected manifold $N$, none of the
strata of $f^{-1}(0)$ has dimension $q$.

\begin{lemma}\label{lemma:incidence}
Let $P$ be a second-countable real-analytic manifold of dimension $p\ge0$, and
let $N$ be a connected compact real-analytic manifold of dimension $q\ge1$
equipped with a smooth positive volume measure $\mathrm{vol}_N$ and product
measure $\mathrm{vol}_N^{\otimes M}$ on $N^M$. Let $\Psi:P\times N\to\C$ be
real analytic with $\Psi(a,\cdot)\not\equiv0$ on $N$ for every $a\in P$. For an
integer $M\ge1$ and any subset $Q\subset P$, define
\begin{equation}\label{eq:abstract-bad}
 \begin{aligned}
 \mathcal B_{M,Q}&:=\{(y_1,\ldots,y_M)\in N^M:
   \Psi(a,y_j)=0\text{ for }j=1,\ldots,M\text{ for some }a\in Q\},\\
 \mathcal B_M&:=\mathcal B_{M,P}.
 \end{aligned}
\end{equation}
For every compact semianalytic subset $Q\subset P$, the set $\mathcal B_{M,Q}$
is compact and subanalytic in $N^M$ with
\begin{equation}\label{eq:incidence-dimension}
 \dim\mathcal B_{M,Q}\le p+M(q-1).
\end{equation}
Moreover, if $M>p$, then $\mathcal B_M$ is Borel and
$\mathrm{vol}_N^{\otimes M}(\mathcal B_M)=0$.
\end{lemma}
\begin{proof}
If $P=\varnothing$, then $\mathcal B_{M,Q}=\mathcal B_M=\varnothing$, so every
assertion holds vacuously (with $\dim\varnothing=-\infty$). Assume $P\neq\varnothing$.

Step~1. We construct an at most countable cover
$\{Q_\ell\}_{\ell\in\Lambda}$ of $P$ by compact semianalytic subsets. If
$p=0$, then $P$ is discrete and second-countable, hence at most countable, and
each singleton $\{a\}\subset P$ is compact and semianalytic in $P$. If $p\ge1$,
choose a countable real-analytic atlas $\{(U_i,\varphi_i)\}_{i\ge1}$ of $P$;
in each open set $\varphi_i(U_i)\subset\R^p$, take all rational-center,
rational-radius closed Euclidean balls $\overline{B_r(c)}\subset\varphi_i(U_i)$.
Each preimage $Q=\varphi_i^{-1}(\overline{B_r(c)})$ is compact (hence closed in
the Hausdorff space $P$), is defined inside $U_i$ by $|\varphi_i(y)-c|^2\le r^2$,
and leaves every point of $P\setminus Q$ with the open neighborhood
$P\setminus Q$ disjoint from $Q$; thus $Q$ is compact and semianalytic in $P$.
Collecting all such singletons (when $p=0$) or preimages (when $p\ge1$) yields
an at most countable family $\{Q_\ell\}_{\ell\in\Lambda}$ of compact
semianalytic subsets of $P$ such that
\[
 P=\bigcup_{\ell\in\Lambda}Q_\ell.
\]

Step~2. For each compact semianalytic subset $Q\subset P$, we show that
the associated incidence set $\mathcal I_Q$ is compact and semianalytic in
$P\times N^M$ and that every parameter fibre of $\mathcal I_Q$ has dimension
at most $M(q-1)$. Fix a compact semianalytic subset $Q\subset P$ and define
\[
 \mathcal I_Q:=\{(a,y_1,\ldots,y_M)\in Q\times N^M:
 \Psi(a,y_j)=0\text{ for }j=1,\ldots,M\}.
\]
Since $Q\times N^M$ is compact semianalytic and
$\sum_{j=1}^M|\Psi(a,y_j)|^2=0$ defines a closed semianalytic subset of
$P\times N^M$, $\mathcal I_Q$ is compact and semianalytic in $P\times N^M$.
For each $a\in Q$, set $A_a:=\Psi(a,\cdot)^{-1}(0)\subset N$ and denote the
fibre of $\mathcal I_Q$ over $a$ by
\[
 (\mathcal I_Q)_a:=\{\mathbf y\in N^M:(a,\mathbf y)\in\mathcal I_Q\}=A_a^M.
\]
If $A_a=\varnothing$, then $\dim(\mathcal I_Q)_a=-\infty\le M(q-1)$. Otherwise,
by \cite[Corollary~2.11]{BierstoneMilman1988} and compactness of $A_a$, choose
a finite semianalytic stratification $A_a=\bigsqcup_{i=1}^m A_{a,i}$ into
connected real-analytic submanifolds with $\dim A_{a,i}\le q-1$ by
\eqref{eq:analytic-zero-set}. The products
$A_{a,i_1}\times\cdots\times A_{a,i_M}$ form a finite semianalytic
stratification of $A_a^M$, so \cite[Remark~2.12]{BierstoneMilman1988} yields
\[
 \dim(\mathcal I_Q)_a
 =\max_{1\le i_1,\ldots,i_M\le m}\sum_{j=1}^M\dim A_{a,i_j}
 \le M(q-1)
 \qquad(a\in Q).
\]

Step~3. We decompose $\mathcal I_Q$ into finitely many connected
real-analytic strata and use the fibre bound from Step~2 to show that
$\dim\mathcal I_Q\le p+M(q-1)$. By
\cite[Corollary~2.11]{BierstoneMilman1988}, $P\times N^M$ admits a locally
finite semianalytic stratification compatible with $\mathcal I_Q$; by
compactness of $\mathcal I_Q$, only finitely many connected real-analytic
strata lie in $\mathcal I_Q$, giving a finite partition
\[
 \mathcal I_Q=\bigsqcup_{j=1}^L S_j
\]
(with $L=0$ and $\dim\mathcal I_Q=-\infty$ if $\mathcal I_Q=\varnothing$). Let
$\pi_P:P\times N^M\to P$ be the parameter projection. For each stratum
$S=S_j$, define
\[
 r:=\max_{x\in S}\rank\bigl(\mathrm d(\pi_P|_S)_x\bigr)\le p,\qquad
 S_{\max}:=\bigl\{x\in S:\rank\bigl(\mathrm d(\pi_P|_S)_x\bigr)=r\bigr\}.
\]
By finiteness of integer ranks and lower semicontinuity of rank, $S_{\max}$ is
a nonempty open submanifold of $S$ on which $\pi_P|_{S_{\max}}$ has constant
rank $r$. Pick $x_0=(a_0,\mathbf y_0)\in S_{\max}$. By the constant-rank
theorem, the fibre $F_{a_0}:=(\pi_P|_{S_{\max}})^{-1}(a_0)$ is a nonempty
embedded real-analytic submanifold of $\{a_0\}\times N^M\cong N^M$ of dimension
$\dim S-r$ contained in $\{a_0\}\times(\mathcal I_Q)_{a_0}$. By the topological
characterization of semianalytic dimension
\cite[Remark~2.12]{BierstoneMilman1988},
\[
 \dim S-r=\dim F_{a_0}\le\dim(\mathcal I_Q)_{a_0}\le M(q-1)
 \quad\Longrightarrow\quad
 \dim S\le r+M(q-1)\le p+M(q-1).
\]
Taking the maximum over $j=1,\ldots,L$ yields $\dim\mathcal I_Q\le p+M(q-1)$.

Step~4. We project $\mathcal I_Q$ onto $N^M$ to prove
\eqref{eq:incidence-dimension}, and for $M>p$ we combine Sard's theorem with
the countable cover from Step~1 to conclude that $\mathcal B_M$ is Borel and
$\mathrm{vol}_N^{\otimes M}$-null. Let $\pi_N:P\times N^M\to N^M$ be the
measurement projection, so
$\mathcal B_{M,Q}=\pi_N(\mathcal I_Q)$. Because $\mathcal I_Q$ is compact
semianalytic, $\mathcal B_{M,Q}$ is compact and subanalytic in $N^M$, and
\cite[Definition~3.1, Lemma~3.4 and Remark~3.5]{BierstoneMilman1988} yield
\[
 \dim\mathcal B_{M,Q}=\dim\pi_N(\mathcal I_Q)\le\dim\mathcal I_Q\le p+M(q-1),
\]
proving \eqref{eq:incidence-dimension}. Assume now that $M>p$. Then every
stratum $S_j$ satisfies
\[
 \dim S_j\le p+M(q-1)<Mq=\dim N^M.
\]
Each $S_j$ is a second-countable smooth manifold and $\pi_N|_{S_j}:S_j\to N^M$
is smooth with $\dim S_j<\dim N^M$; since $\mathrm{vol}_N^{\otimes M}$ has a
smooth positive density in every coordinate chart of $N^M$, Sard's theorem
implies $\mathrm{vol}_N^{\otimes M}(\pi_N(S_j))=0$ for every $j=1,\ldots,L$.
Hence
\[
 \mathrm{vol}_N^{\otimes M}(\mathcal B_{M,Q})
 \le\sum_{j=1}^L\mathrm{vol}_N^{\otimes M}(\pi_N(S_j))=0.
\]
Finally,
\[
 \mathcal B_M=\bigcup_{\ell\in\Lambda}\mathcal B_{M,Q_\ell}
\]
is an at most countable union of compact null sets, hence Borel with
$\mathrm{vol}_N^{\otimes M}(\mathcal B_M)=0$.
\end{proof}

\begin{remark}
For complex-valued $\Psi$, the zero-set estimate
\eqref{eq:analytic-zero-set} gives real codimension at least one.
Thus each measurement contributes one to the codimension bound in
\eqref{eq:incidence-dimension}. A bound of two would follow from
transversality of the real and imaginary parts at their common zeros.
\end{remark}

\section{Random finite far-field measurements}\label{sec:random}
Fix $M\ge1$ and a Borel probability measure $\mu$ satisfying
\eqref{eq:law}. We write $\mathrm{vol}_Z^{\otimes M}$ for the product
measure on $Z^M$. With the usual surface measure,
$\sigma_{\Sphere}(\Sphere)=4\pi$ and $\mathrm{vol}_Z(Z)=16\pi^2$.
By the Radon--Nikodym theorem, $\mu$ has a nonnegative Borel density
$g\in L^1(Z,\mathrm{vol}_Z)$ with $\dd\mu=g\dd\mathrm{vol}_Z$, and Tonelli's
theorem yields
\begin{equation}\label{eq:product-law}
 \dd\mu^{\otimes M}(z_1,\ldots,z_M)
 =\left(\prod_{j=1}^Mg(z_j)\right)\dd\mathrm{vol}_Z^{\otimes M}(z_1,\ldots,z_M),
 \qquad
 \mu^{\otimes M}\ll\mathrm{vol}_Z^{\otimes M}.
\end{equation}
Let $\mathbf z=(z_1,\ldots,z_M)$ have law $\mu^{\otimes M}$ and let
$\F_{\BC,\mathbf z}$ be as in \eqref{eq:sampled-map}. The pairs $z_j$
are independent, although the two directions within a pair may be dependent.

Write the parameter diagonal as
\begin{equation}\label{eq:parameter-diagonal}
 \Delta_\Theta:=\{(\alpha,\alpha):\alpha\in\Theta\}.
\end{equation}
Applying Lemma~\ref{lemma:incidence} to the off-diagonal pair manifold
$P=(\Theta\times\Theta)\setminus\Delta_\Theta$ establishes uniform random
identifiability on $\Theta$ for both boundary conditions.

\begin{theorem}\label{theorem:main}
Under Assumption~\ref{assumption:geometry}, the sampling law \eqref{eq:law},
and the sampling convention of Section~\ref{sec:random}, fix $k>0$ and an
integer
\begin{equation}\label{eq:main-count}
 M\ge2d+1.
\end{equation}
For each $\BC\in\{\Dir,\Neu\}$ there exists a Borel set
$\mathcal N_{M,\BC}\subset Z^M$ with
$\mu^{\otimes M}(\mathcal N_{M,\BC})=0$ such that $\F_{\BC,\mathbf z}$ is
injective on $\Theta$ whenever $\mathbf z\notin\mathcal N_{M,\BC}$. Hence
$\mathcal N_{M,\Dir}\cup\mathcal N_{M,\Neu}$ is Borel and $\mu^{\otimes M}$-null,
and for every $\mathbf z\notin\mathcal N_{M,\Dir}\cup\mathcal N_{M,\Neu}$ both
$\F_{\Dir,\mathbf z}$ and $\F_{\Neu,\mathbf z}$ are separately injective on
$\Theta$.
\end{theorem}
\begin{proof}
Fix $\BC\in\{\Dir,\Neu\}$ and define
\[
 P:=(\Theta\times\Theta)\setminus\Delta_\Theta.
\]
Since $\Theta\subset\R^d$ is nonempty ($0\in\Theta$) and open and
$\Delta_\Theta$ is closed in $\Theta\times\Theta$, $P$ is a nonempty open
subset of $\R^{2d}$, hence a second-countable real-analytic manifold of
dimension $p=2d$. Define
\[
 \Psi_\BC:P\times Z\longrightarrow\C,\qquad
 \Psi_\BC((\alpha_1,\alpha_2),z):=u_{\alpha_1,\BC}^\infty(z)-u_{\alpha_2,\BC}^\infty(z).
\]
By Theorem~\ref{theorem:analytic}, $\Psi_\BC$ is jointly real analytic on
$P\times Z$. By \eqref{eq:full-injectivity}, for every $(\alpha_1,\alpha_2)\in P$ the
map $z\mapsto\Psi_\BC((\alpha_1,\alpha_2),z)$ is not identically zero on the
connected compact $4$-dimensional real-analytic manifold $Z$ \eqref{eq:direction-space}.
Applying Lemma~\ref{lemma:incidence} with $N=Z$, $q=4$, $p=2d$, and $M>2d$
gives a Borel exceptional set $\mathcal N_{M,\BC}:=\mathcal B_M\subset Z^M$ satisfying
\[
 \mathrm{vol}_Z^{\otimes M}(\mathcal N_{M,\BC})=0
 \quad\Longrightarrow\quad
 \mu^{\otimes M}(\mathcal N_{M,\BC})=0,
\]
by \eqref{eq:product-law}. For every $\mathbf z\notin\mathcal N_{M,\BC}$,
$\F_{\BC,\mathbf z}(\alpha_1)=\F_{\BC,\mathbf z}(\alpha_2)$ implies
$(\alpha_1,\alpha_2)\notin P$ by definition of $\mathcal B_M$, and hence
$\alpha_1=\alpha_2$.

Finally, $\mathcal N_{M,\Dir}\cup\mathcal N_{M,\Neu}$ is a finite union of
Borel $\mu^{\otimes M}$-null sets, and for every
$\mathbf z\notin\mathcal N_{M,\Dir}\cup\mathcal N_{M,\Neu}$ both
$\F_{\Dir,\mathbf z}$ and $\F_{\Neu,\mathbf z}$ are separately injective on
$\Theta$.
\end{proof}

We next compare the sufficient count \eqref{eq:main-count} with a necessary
topological lower bound valid for any deterministic sampling system.

\begin{proposition}\label{proposition:lower-bound}
Under Assumption~\ref{assumption:geometry}, fix $k>0$ and an integer $M\ge1$.
If, for some $\BC\in\{\Dir,\Neu\}$, a deterministic sampling system
$\mathbf z\in Z^M$ makes $\F_{\BC,\mathbf z}$ injective on $\Theta$, then
\begin{equation}\label{eq:lower-full}
 2M\ge d.
\end{equation}
\end{proposition}
\begin{proof}
Suppose to the contrary that $2M<d$. Let $\iota:\C^M\xrightarrow{\sim}\R^{2M}$
be the real-linear identification splitting real and imaginary parts, and let
$\iota_{\mathrm{inc}}:\R^{2M}\hookrightarrow\R^d$ be the coordinate inclusion
$v\mapsto(v,0)$. By Theorem~\ref{theorem:analytic}, $\F_{\BC,\mathbf z}$ is
continuous on $\Theta$, so the composition
\[
 \widetilde\F:=\iota_{\mathrm{inc}}\circ\iota\circ\F_{\BC,\mathbf z}:
 \Theta\longrightarrow\R^d
\]
is continuous and injective. Because $\Theta\subset\R^d$ is open and nonempty
($0\in\Theta$), Brouwer's invariance of domain \cite[Theorem~2B.3]{Hatcher2002}
implies that $\widetilde\F(\Theta)$ is a nonempty open subset of $\R^d$. Yet
$\widetilde\F(\Theta)\subset\R^{2M}\times\{0\}^{d-2M}\subsetneq\R^d$, a proper
linear subspace with empty interior in $\R^d$, a contradiction.
\end{proof}

\begin{remark}
The necessary bound $M\ge\lceil d/2\rceil$ in
Proposition~\ref{proposition:lower-bound} follows from invariance of domain.
The sufficient bound $M\ge 2d+1$ in Theorem~\ref{theorem:main} follows
from the dimension estimate for the incidence set associated with pairs
of distinct parameters.
\end{remark}

\begin{corollary}\label{corollary:aperture}
Under the assumptions of Theorem~\ref{theorem:main}, the conclusion of
Theorem~\ref{theorem:main} remains valid whenever $\mu$ is concentrated on a
prescribed Borel subset $A\subset Z$ (that is, $\mu(A)=1$) with
$\mathrm{vol}_Z(A)>0$. In particular, incident and observation directions may
be restricted to fixed positive-area apertures.
\end{corollary}
\begin{proof}
By \eqref{eq:product-law}, the exceptional set in
Theorem~\ref{theorem:main} has $\mu^{\otimes M}$-measure zero also when
$\mu(A)=1$.
\end{proof}

\begin{remark}
Sampling at a fixed incident direction, exact backscattering, and sampling
on a finite angular grid give rise to measures singular with respect to
$\mathrm{vol}_Z$. These measures do not satisfy \eqref{eq:law}.
\end{remark}

When one target obstacle is fixed independently before sampling, the parameter
dimension in Lemma~\ref{lemma:incidence} drops from $2d$ to $d$, reducing the
sufficient sample count accordingly.

\begin{corollary}\label{corollary:target}
Under Assumption~\ref{assumption:geometry}, the sampling law \eqref{eq:law},
and the sampling convention of Section~\ref{sec:random}, fix $k>0$, an integer
$M\ge d+1$, and $\alpha^\dagger\in\Theta$ independently of the samples. For
each $\BC\in\{\Dir,\Neu\}$, there exists a Borel set
$\mathcal N_{M,\BC,\alpha^\dagger}\subset Z^M$ (which may depend on
$\alpha^\dagger$ and $\BC$) with
$\mu^{\otimes M}(\mathcal N_{M,\BC,\alpha^\dagger})=0$ such that, for every
$\mathbf z\notin\mathcal N_{M,\BC,\alpha^\dagger}$,
\[
 \F_{\BC,\mathbf z}(\alpha)=\F_{\BC,\mathbf z}(\alpha^\dagger),\quad
 \alpha\in\Theta
 \qquad\Longrightarrow\qquad \alpha=\alpha^\dagger.
\]
\end{corollary}
\begin{proof}
Fix $\BC\in\{\Dir,\Neu\}$. Since $\Theta\subset\R^d$ is nonempty open,
$P:=\Theta\setminus\{\alpha^\dagger\}$ is a nonempty open subset of $\R^d$,
hence a second-countable real-analytic manifold of dimension $d$. Define
$\Psi_{\BC,\alpha^\dagger}:P\times Z\to\C$ by
$\Psi_{\BC,\alpha^\dagger}(\alpha,z):=u_{\alpha,\BC}^\infty(z)-u_{\alpha^\dagger,\BC}^\infty(z)$.
By Theorem~\ref{theorem:analytic} and \eqref{eq:full-injectivity},
$\Psi_{\BC,\alpha^\dagger}$ is real analytic and
$\Psi_{\BC,\alpha^\dagger}(\alpha,\cdot)\not\equiv0$ on $Z$ for every
$\alpha\in P$. Since $M\ge d+1>d$, Lemma~\ref{lemma:incidence} (with $N=Z$,
$q=4$) and \eqref{eq:product-law} yield a Borel set
$\mathcal N_{M,\BC,\alpha^\dagger}\subset Z^M$ with
$\mu^{\otimes M}(\mathcal N_{M,\BC,\alpha^\dagger})=0$ outside which
$\F_{\BC,\mathbf z}(\alpha)=\F_{\BC,\mathbf z}(\alpha^\dagger)$ for
$\alpha\in\Theta$ implies $\alpha\notin P$, hence $\alpha=\alpha^\dagger$.
\end{proof}

\section{Sparse identifiability}\label{sec:sparse}
For each pair of supports $I,J$, the competing shapes depend on at most
$|I|+|J|\le 2s$ parameters. Applying Lemma~\ref{lemma:incidence} separately
to each pair gives the uniform bound $M\ge 2s+1$ of
\cite[Corollary~2.8]{APSS2026}.

For an integer $1\le s\le d$, recall the support $\supp\alpha$ and the
$s$-sparse subset $\Theta_s\subset\Theta$ from \eqref{eq:sparse}. Membership in $\Theta$ ensures positivity of the radial function. For any subset
$I\subset\{1,\ldots,d\}$, define the coordinate subspace
\begin{equation}\label{eq:support-space}
 E_I:=\{\alpha\in\R^d:\alpha_j=0\text{ for }j\notin I\},
\end{equation}
so that
\[
 \Theta_s=\bigcup_{|I|\le s}(\Theta\cap E_I)=\bigcup_{|I|=s}(\Theta\cap E_I).
\]
If a deterministic sampling system $\mathbf z\in Z^M$ makes
$\F_{\BC,\mathbf z}$ injective on $\Theta_s$, then for any
$I\subset\{1,\ldots,d\}$ with $|I|=s$, the restriction
$\F_{\BC,\mathbf z}|_{\Theta\cap E_I}$ is continuous and injective on the
nonempty open subset $\Theta\cap E_I$ of $E_I\cong\R^s$ (since $0\in\Theta$).
Repeating the invariance-of-domain argument of
Proposition~\ref{proposition:lower-bound} on $E_I$ yields the necessary bound
\begin{equation}\label{eq:lower-sparse}
 2M\ge s.
\end{equation}

Counting the dimension of each ordered support pair $(I,J)$ yields the
following sufficient uniform sparse sampling theorem.

\begin{theorem}\label{theorem:sparse}
Under Assumption~\ref{assumption:geometry}, the sampling law \eqref{eq:law},
and the sampling convention of Section~\ref{sec:random}, fix $k>0$, an integer
$1\le s\le d$, and an integer $M\ge2s+1$. There exists a Borel set
$\mathcal N_{M,s}\subset Z^M$ with $\mu^{\otimes M}(\mathcal N_{M,s})=0$ such
that, for every $\mathbf z\notin\mathcal N_{M,s}$ and both
$\BC\in\{\Dir,\Neu\}$ separately, the sampled map $\F_{\BC,\mathbf z}$ is
injective on $\Theta_s$.
\end{theorem}
\begin{proof}
Fix $\BC\in\{\Dir,\Neu\}$ and ordered subsets $I,J\subset\{1,\ldots,d\}$ with
$|I|,|J|\le s$, and define
\[
 P_{I,J}:=\bigl((\Theta\cap E_I)\times(\Theta\cap E_J)\bigr)\setminus\Delta_\Theta.
\]
When $I=J=\varnothing$, $\Theta\cap E_\varnothing=\{0\}$ gives
$P_{\varnothing,\varnothing}=\varnothing$. Whenever $|I|+|J|\ge1$, the product
$(\Theta\cap E_I)\times(\Theta\cap E_J)$ is a nonempty open subset of
$E_I\times E_J\cong\R^{|I|+|J|}$ containing $(0,0)$.
The diagonal $\Delta_\Theta\cap(E_I\times E_J)$ is relatively closed
in this product and has dimension $|I\cap J|<|I|+|J|$.
Its complement $P_{I,J}$ in the product is therefore nonempty and open
in $E_I\times E_J$. Thus $P_{I,J}$ is a
second-countable real-analytic manifold of dimension
\[
 \dim P_{I,J}=|I|+|J|\le 2s<M.
\]
Define $\Psi_{\BC,I,J}:P_{I,J}\times Z\to\C$ by
$\Psi_{\BC,I,J}((\alpha_1,\alpha_2),z):=u_{\alpha_1,\BC}^\infty(z)-u_{\alpha_2,\BC}^\infty(z)$.
By Theorem~\ref{theorem:analytic} and \eqref{eq:full-injectivity}, $\Psi_{\BC,I,J}$
is real analytic and $\Psi_{\BC,I,J}((\alpha_1,\alpha_2),\cdot)\not\equiv0$ on
$Z$ for every $(\alpha_1,\alpha_2)\in P_{I,J}$. Lemma~\ref{lemma:incidence}
(with $N=Z$, $q=4$) and \eqref{eq:product-law} yield a Borel set
$\mathcal N_{M,\BC,I,J}\subset Z^M$ with
$\mu^{\otimes M}(\mathcal N_{M,\BC,I,J})=0$ such that no
$(\alpha_1,\alpha_2)\in P_{I,J}$ satisfies
$\F_{\BC,\mathbf z}(\alpha_1)=\F_{\BC,\mathbf z}(\alpha_2)$ when
$\mathbf z\notin\mathcal N_{M,\BC,I,J}$. Set
\[
 \mathcal N_{M,s}:=\bigcup_{\BC\in\{\Dir,\Neu\}}
 \bigcup_{\substack{|I|,|J|\le s\\ |I|+|J|\ge1}}\mathcal N_{M,\BC,I,J}.
\]
As a finite union of Borel null sets, $\mathcal N_{M,s}$ is Borel with
$\mu^{\otimes M}(\mathcal N_{M,s})=0$. For any $\mathbf z\notin\mathcal N_{M,s}$,
any $\BC\in\{\Dir,\Neu\}$, and any distinct $\alpha_1,\alpha_2\in\Theta_s$,
taking $I=\supp\alpha_1$ and $J=\supp\alpha_2$ gives $|I|,|J|\le s$,
$|I|+|J|\ge1$, and $(\alpha_1,\alpha_2)\in P_{I,J}$, hence
$\F_{\BC,\mathbf z}(\alpha_1)\ne\F_{\BC,\mathbf z}(\alpha_2)$.
\end{proof}

\begin{remark}
The sufficient bound $M\ge 2s+1$ in Theorem~\ref{theorem:sparse}
follows from $\dim P_{I,J}=|I|+|J|\le 2s$ for each nonempty $P_{I,J}$,
independently of the ambient dimension $d$.
\end{remark}

As in Corollary~\ref{corollary:target}, fixing one sparse target before
sampling reduces the dimension bound for the competing parameters
from $2s$ to $s$. Hence $M\ge s+1$ suffices.

\begin{corollary}\label{corollary:sparse-target}
Under Assumption~\ref{assumption:geometry}, the sampling law \eqref{eq:law},
and the sampling convention of Section~\ref{sec:random}, fix $k>0$, an integer
$1\le s\le d$, an integer $M\ge s+1$, and $\alpha^\dagger\in\Theta_s$
independently of the samples. There exists a Borel set
$\mathcal N_{M,s,\alpha^\dagger}\subset Z^M$ (which may depend on
$\alpha^\dagger$) with $\mu^{\otimes M}(\mathcal N_{M,s,\alpha^\dagger})=0$
such that, for every $\mathbf z\notin\mathcal N_{M,s,\alpha^\dagger}$ and both
$\BC\in\{\Dir,\Neu\}$ separately,
\[
 \F_{\BC,\mathbf z}(\alpha)=\F_{\BC,\mathbf z}(\alpha^\dagger),\quad
 \alpha\in\Theta_s
 \qquad\Longrightarrow\qquad \alpha=\alpha^\dagger.
\]
\end{corollary}
\begin{proof}
Since $1\le s\le d$, we have $\Theta_s=\bigcup_{|I|=s}(\Theta\cap E_I)$. For
each $I\subset\{1,\ldots,d\}$ with $|I|=s$ and each $\BC\in\{\Dir,\Neu\}$, set
\[
 P_I:=(\Theta\cap E_I)\setminus\{\alpha^\dagger\},\qquad
 \Psi_{\BC,\alpha^\dagger}(\alpha,z):=u_{\alpha,\BC}^\infty(z)-u_{\alpha^\dagger,\BC}^\infty(z).
\]
Because $\Theta\cap E_I$ is a nonempty open subset of $E_I\cong\R^s$ ($s\ge1$),
$P_I$ is a nonempty open subset of $E_I$, hence a second-countable
real-analytic manifold of dimension $s<M$. By Theorem~\ref{theorem:analytic}
and \eqref{eq:full-injectivity}, $\Psi_{\BC,\alpha^\dagger}|_{P_I\times Z}$ is real
analytic and $\Psi_{\BC,\alpha^\dagger}(\alpha,\cdot)\not\equiv0$ on $Z$ for
every $\alpha\in P_I$. Lemma~\ref{lemma:incidence} (with $N=Z$, $q=4$) and
\eqref{eq:product-law} yield a Borel null set
$\mathcal N_{M,\BC,I,\alpha^\dagger}\subset Z^M$. Setting
\[
 \mathcal N_{M,s,\alpha^\dagger}
 :=\bigcup_{\BC\in\{\Dir,\Neu\}}\bigcup_{|I|=s}\mathcal N_{M,\BC,I,\alpha^\dagger}
\]
gives a finite union of Borel null sets outside which
$\F_{\BC,\mathbf z}(\alpha)=\F_{\BC,\mathbf z}(\alpha^\dagger)$ for
$\alpha\in\Theta_s$ forces $\alpha=\alpha^\dagger$.
\end{proof}

\begin{remark}
For a fixed target, the smaller sample counts in
Corollaries~\ref{corollary:target} and~\ref{corollary:sparse-target}
are possible because the exceptional sets
$\mathcal N_{M,\BC,\alpha^\dagger}$ and $\mathcal N_{M,s,\alpha^\dagger}$ may
depend on the prescribed target $\alpha^\dagger$.
\end{remark}

\section{Linearized injectivity for the two boundary conditions}\label{sec:linearized}
We prove that $\mathrm d\F_\BC(\alpha)[h]=0$ implies $h=0$.
The Dirichlet proof uses Cauchy data for one incident wave. The Neumann
proof uses the boundary traces of total fields for all incident directions.

\subsection{Shape velocities and the physical derivative}\label{subsec:shape-velocities}
We differentiate the variational formulation of Section~\ref{sec:analytic}
under $C_c^{1,\beta}$ deformations for both boundary conditions.

Under Assumption~\ref{assumption:geometry}, fix $k>0$ and $\alpha\in\Theta$,
set $D:=D_\alpha$ and $\Gamma:=\partial D$, and write $\nu:=\nu_\alpha$ for the
outward unit normal to $D$. Denote by $\nabla_{\Sphere}r_\alpha(\omega)\in T_\omega\Sphere$
the surface gradient of $r_\alpha$ on $\Sphere$, characterized by
$\nabla_{\Sphere}r_\alpha(\omega)\cdot v=\mathrm dr_\alpha(\omega)[v]$ for all
$v\in T_\omega\Sphere$. For $h=(h_1,\ldots,h_d)\in\R^d$, define
\begin{equation}\label{eq:eta-h}
 \eta_h(\omega):=\sum_{j=1}^dh_jY_j(\omega),\qquad
 V_h(X_\alpha(\omega))=\eta_h(\omega)\omega
 \qquad(\omega\in\Sphere),
\end{equation}
identifying $V_h$ with the smooth compactly supported extension
$V_h=\sum_{j=1}^dh_jV_j$ from
\eqref{eq:deformation-fields}--\eqref{eq:deformation-map} at $\alpha^0=\alpha$.
The outward unit normal and normal velocity are given by
\begin{align}
 \nu(X_\alpha(\omega))
 &=\frac{r_\alpha(\omega)\omega-\nabla_{\Sphere}r_\alpha(\omega)}
 {\sqrt{r_\alpha(\omega)^2+|\nabla_{\Sphere}r_\alpha(\omega)|^2}},
 \label{eq:normal}\\
 \omega\cdot\nu(X_\alpha(\omega))
 &=\frac{r_\alpha(\omega)}
 {\sqrt{r_\alpha(\omega)^2+|\nabla_{\Sphere}r_\alpha(\omega)|^2}}>0,
 \label{eq:star-normal-positive}\\
 \rho_h(X_\alpha(\omega))
 &:=V_h(X_\alpha(\omega))\cdot\nu(X_\alpha(\omega))
 =\eta_h(\omega)\,\omega\cdot\nu(X_\alpha(\omega)).
 \label{eq:rho-h}
\end{align}
Because $r_\alpha\in C^{2,\beta}(\Sphere)$ and $X_\alpha:\Sphere\to\Gamma$ is a
$C^{2,\beta}$ embedding (Proposition~\ref{proposition:geometry}), we have
$\nu\in C^{1,\beta}(\Gamma;\R^3)$ and $\rho_h\in C^{1,\beta}(\Gamma)$.
Moreover, by \eqref{eq:star-normal-positive} and the linear independence of
$Y_1,\ldots,Y_d$,
\begin{equation}\label{eq:rho-coeff-injective}
 \rho_h=0\text{ on }\Gamma\quad\Longrightarrow\quad
 \eta_h=0\text{ on }\Sphere\quad\Longrightarrow\quad h=0.
\end{equation}

More generally, let $V\in C_c^{1,\beta}(\R^3;\R^3)$ be a real vector field with
normal velocity $\rho:=V\cdot\nu\in C^{1,\beta}(\Gamma)$. Choose $R>0$ and
$\tau>0$ such that $\overline D\cup\supp V\subset B_{R-2\tau}$,
and set
\[
 \Omega:=B_R\setminus\overline D,\qquad
 \Gamma_R:=\partial B_R,\qquad
 U_{\mathrm{in}}:=B_R\setminus\overline{B_{R-\tau}},\qquad
 \Phi_t:=I+tV,\qquad D_t:=\Phi_t(D).
\]
For real $t$ with $|t|\norm{\mathrm DV}_{L^\infty(\R^3)}<1$, the contraction
and inverse-function argument of Lemma~\ref{lemma:deformation} shows that
$\Phi_t$ is a global $C^{1,\beta}$ diffeomorphism equal to $I$ on
$\R^3\setminus B_{R-2\tau}$ (in particular on $U_{\mathrm{in}}$ and near
$\Gamma_R$), so $D_t$ is a $C^{1,\beta}$ (in particular Lipschitz) domain with
$\Phi_t(\Omega)=\Omega_t:=B_R\setminus\overline{D_t}$.

Fix $\theta\in\Sphere$ and $\BC\in\{\Dir,\Neu\}$. On $\Omega$, set
$V_\Dir:=\{v\in H^1(\Omega):\gamma_0v=0\}$ and $V_\Neu:=H^1(\Omega)$, where
$\gamma_0,\gamma_R$ denote the traces on $\Gamma,\Gamma_R$, respectively. Put
\[
 J_t:=I_3+t\mathrm DV,\qquad q_t:=\det J_t,\qquad A_t:=q_tJ_t^{-1}J_t^{-T},
\]
and define the $t$-dependent sesquilinear form $a_t$ and operator
$\mathcal A_{t,\BC}\in\mathcal L(V_\BC,V_\BC^*)$ by
\begin{equation}\label{eq:t-form}
 (\mathcal A_{t,\BC}v)(\psi)=a_t(v,\psi)
 :=\int_\Omega\bigl(A_t\nabla v\cdot\nabla\overline\psi
   -k^2q_tv\overline\psi\bigr)\dd x
   -\langle T_k\gamma_Rv,\gamma_R\psi\rangle
 \qquad(v,\psi\in V_\BC).
\end{equation}
Because $t\mapsto(A_t,q_t)$ is real analytic in
$L^\infty(\Omega;\R^{3\times3})\times L^\infty(\Omega;\R)$ and
$\mathcal A_{0,\BC}$ is invertible by the G\aa rding inequality, Fredholm
alternative, and unique continuation argument of Lemma~\ref{lemma:analytic-solution},
the unique solution $v_t:=\mathcal A_{t,\BC}^{-1}\ell_\theta\in V_\BC$ of
$a_t(v_t,\psi)=\ell_\theta(\psi)$ (with $\ell_\theta$ as in \eqref{eq:rhs})
depends real analytically on $t$ near $0$. Set $u_t:=v_t\circ\Phi_t^{-1}$ on
$\Omega_t$, and extend $u_t$ to $\R^3\setminus\overline{B_R}$ by
$u^i(\cdot,\theta)+u_t^s$, where
$u_t^s\in H^1_{\mathrm{loc}}(\R^3\setminus\overline{B_R})$ is the unique
radiating Helmholtz solution with Dirichlet trace
$\gamma_Ru_t-\gamma_Ru^i(\cdot,\theta)$ on $\Gamma_R$. By \eqref{eq:transparent}
and the invertibility of $\mathcal A_{t,\BC}$, this extension matches both
Dirichlet and weak radial traces across $\Gamma_R$ and gives the unique weak
scattering solution $u_t=u^i(\cdot,\theta)+u_t^s$ for $D_t$ with outgoing,
decaying scattered field $u_t^s$. Put $u:=u_0=u_{\alpha,\BC}(\cdot,\theta)$,
$u_0^s:=u_{\alpha,\BC}^s(\cdot,\theta)$, and
\begin{equation}\label{eq:material-derivative}
 \dot v:=\left.\frac{\mathrm dv_t}{\mathrm dt}\right|_{t=0}
 \in V_\BC\subset H^1(\Omega).
\end{equation}
Because $\Gamma$ is of class $C^{2,\beta}$ and $u$ solves the homogeneous
Dirichlet or Neumann Helmholtz problem, boundary and interior elliptic
regularity \cite[Theorems~4.16 and~4.18]{McLean2000} yield
$u\in H^2(\Omega)$ and $u\in C^\infty(\R^3\setminus\overline D)$.

Define the physical derivative $w_{V,\theta}^\BC$ on $\R^3\setminus\overline D$
by
\begin{equation}\label{eq:physical-derivative}
 w_{V,\theta}^\BC:=
 \begin{cases}
  \dot v-V\cdot\nabla u\in H^1(\Omega) & \text{in }\Omega,\\
  \text{the radiating exterior Helmholtz solution with Dirichlet trace }\gamma_R\dot v
   & \text{in }\R^3\setminus\overline{B_R}.
 \end{cases}
\end{equation}
The next lemma shows that $w_{V,\theta}^\BC$ is a radiating Helmholtz solution
outside $\overline D$ whose far-field pattern equals the $t$-derivative of
$u_t^\infty(\cdot,\theta)$ at $t=0$.

\begin{lemma}\label{lemma:physical-derivative}
Under Assumption~\ref{assumption:geometry}, fix $k>0$, $\alpha\in\Theta$,
$\theta\in\Sphere$, $\BC\in\{\Dir,\Neu\}$, and a real vector field
$V\in C_c^{1,\beta}(\R^3;\R^3)$, with $v_t$, $u_t$, $\dot v$, and
$w_{V,\theta}^\BC$ defined by \eqref{eq:t-form}--\eqref{eq:physical-derivative}.
Then $w_{V,\theta}^\BC$ is a radiating solution of $(\Delta+k^2)w_{V,\theta}^\BC=0$
in $\R^3\setminus\overline D$ satisfying
\begin{equation}\label{eq:physical-derivative-ff}
 (w_{V,\theta}^\BC)^\infty
 =\left.\frac{\mathrm d}{\mathrm dt}u_t^\infty(\cdot,\theta)\right|_{t=0}.
\end{equation}
Consequently,
\begin{equation}\label{eq:vanishing-physical-derivative}
 (w_{V,\theta}^\BC)^\infty=0\quad\Longrightarrow\quad
 w_{V,\theta}^\BC=0\text{ in }\R^3\setminus\overline D
 \quad\Longrightarrow\quad
 \dot v=V\cdot\nabla u\text{ in }\Omega,
\end{equation}
and in particular, when $V=V_h$ as in \eqref{eq:eta-h}, we have
$\Phi_t=\Phi_{th}$ from Lemma~\ref{lemma:deformation}, $D_t=D_{\alpha+th}$,
and
\begin{equation}\label{eq:radial-physical-derivative}
 (w_{V_h,\theta}^\BC)^\infty(\hat x)
 =\left.\frac{\mathrm d}{\mathrm dt}u_{\alpha+th,\BC}^\infty(\hat x,\theta)\right|_{t=0}
 =\mathrm d_\alpha u_{\alpha,\BC}^\infty(\hat x,\theta)[h]
 =\bigl(\mathrm d\F_\BC(\alpha)[h]\bigr)(\hat x,\theta).
\end{equation}
\end{lemma}
\begin{proof}
For small $t\ne0$, define the difference quotient $w_t:=(u_t-u)/t$ on
$\R^3\setminus(\overline D\cup\overline{D_t})$. We show that
$w_t\to w_{V,\theta}^\BC$ in $L^2_{\mathrm{loc}}(\R^3\setminus\overline D)$
(meaning $L^2(E)$ convergence on every compact $E\subset\R^3\setminus\overline D$,
which lies in $\R^3\setminus\overline{D_t}$ for small $|t|$) on three regions
covering $\R^3\setminus\overline D$ up to the measure-zero sphere $\Gamma_R$:
\begin{enumerate}
\item On any compact $\Omega'\Subset\Omega$, the pullback relation
$u_t=v_t\circ\Phi_t^{-1}$ gives
\[
 w_t
 =\left(\frac{v_t-u}{t}\right)\circ\Phi_t^{-1}
   +\frac{u\circ\Phi_t^{-1}-u}{t}
 \longrightarrow \dot v-V\cdot\nabla u=w_{V,\theta}^\BC
 \qquad\text{in }L^2(\Omega'),
\]
which follows from $(v_t-u)/t\to\dot v$ in $H^1(\Omega)$, the uniform convergence
$(\Phi_t^{-1}(y)-y)/t=-V(\Phi_t^{-1}(y))\to-V(y)$ on $\R^3$, and
$u\in C^\infty(\Omega)$.
\item On the inner collar $U_{\mathrm{in}}$, $\Phi_t=I$ and $V=0$, so
$w_t=(v_t-u)/t\to\dot v=w_{V,\theta}^\BC$ in $H^1(U_{\mathrm{in}})$.
\item On $\R^3\setminus\overline{B_R}$, the incident wave cancels:
$w_t=(u_t^s-u_0^s)/t$ is radiating with Dirichlet trace
$\gamma_Rw_t=\gamma_R((v_t-u)/t)\to\gamma_R\dot v$ in $H^{1/2}(\Gamma_R)$, so
boundedness of the radiating exterior Helmholtz Dirichlet solution operator
$H^{1/2}(\Gamma_R)\to H^1(B_L\setminus\overline{B_R})$ gives
$w_t\to w_{V,\theta}^\BC$ in $H^1(B_L\setminus\overline{B_R})$ for every $L>R$.
\end{enumerate}
For any $\varphi\in C_c^\infty(\R^3\setminus\overline D)$, uniform convergence
$\Phi_t\to I$ implies $\overline{D_t}\cap\supp\varphi=\varnothing$ for small
$|t|$, so $\supp\varphi\subset\R^3\setminus(\overline D\cup\overline{D_t})$,
$(\Delta+k^2)w_t=0$ on a neighborhood of $\supp\varphi$, and
\[
 0=\int_{\supp\varphi}w_t\,(\Delta+k^2)\varphi\dd x
 \longrightarrow
 \int_{\R^3\setminus\overline D}w_{V,\theta}^\BC\,(\Delta+k^2)\varphi\dd x
 \qquad(t\to0).
\]
Hence $(\Delta+k^2)w_{V,\theta}^\BC=0$ in $\R^3\setminus\overline D$, and
$w_{V,\theta}^\BC$ is radiating by definition \eqref{eq:physical-derivative}.
Differentiating the fixed-sphere far-field representation
\eqref{eq:farfield-sphere} at $t=0$ (with
$f_t:=\gamma_Rv_t-\gamma_Ru^i(\cdot,\theta)$ and $f'_0=\gamma_R\dot v$) yields
\eqref{eq:physical-derivative-ff}. By Rellich's lemma and unique continuation
\cite[Chapter~2]{ColtonKress2013}, $(w_{V,\theta}^\BC)^\infty=0$ implies
$w_{V,\theta}^\BC=0$ in $\R^3\setminus\overline D$, giving $\dot v=V\cdot\nabla u$
in $\Omega$ as in \eqref{eq:vanishing-physical-derivative}. Finally, when
$V=V_h$ as in \eqref{eq:eta-h}, we have $\Phi_t=\Phi_{th}$ from
Lemma~\ref{lemma:deformation} and $D_t=D_{\alpha+th}$, so
\eqref{eq:full-map-derivative} and \eqref{eq:physical-derivative-ff} yield
\eqref{eq:radial-physical-derivative}.
\end{proof}

\begin{remark}
Classical characterizations of domain derivatives appear in
\cite[Theorem~2.1 and the proof of Lemma~2.2]{Kirsch1993},
\cite[Theorem~5.7]{Potthast1996}, and \cite{Hettlich1995,Hettlich1998}.
For the Neumann problem, the variational identity in
Lemma~\ref{lemma:physical-derivative} requires only $C^{1,\beta}(\Gamma)$
regularity of the normal velocity in Proposition~\ref{proposition:hard-normal-linearized}.
\end{remark}

\subsection{Sound-soft linearized injectivity}\label{subsec:soft-linearized}
For the sound-soft (Dirichlet) problem, a vanishing physical derivative forces
both Cauchy traces of the total field to vanish wherever the normal velocity is
nonzero. This vanishing Cauchy-data property yields linearized injectivity for
the angular far-field map $\alpha\mapsto u_{\alpha,\Dir}^\infty(\cdot,\theta)\in
C(\Sphere;\C)$ associated with a single fixed incident plane wave.

\begin{proposition}\label{proposition:soft-linearized}
Under Assumption~\ref{assumption:geometry}, fix $k>0$. For every
$\alpha\in\Theta$ and every $\theta\in\Sphere$, the real-linear map
\[
 \R^d\ni h\longmapsto
 \mathrm d_\alpha u_{\alpha,\Dir}^\infty(\cdot,\theta)[h]\in C(\Sphere;\C)
\]
is injective.
\end{proposition}
\begin{proof}
Take $V=V_h$ and $u=u_{\alpha,\Dir}(\cdot,\theta)$ in
Subsection~\ref{subsec:shape-velocities}, and suppose
$\mathrm d_\alpha u_{\alpha,\Dir}^\infty(\cdot,\theta)[h]=0$ on $\Sphere$. By
\eqref{eq:radial-physical-derivative} and
\eqref{eq:vanishing-physical-derivative}, $\dot v=V_h\cdot\nabla u$ in
$\Omega$, while $\dot v\in V_\Dir$ gives $\gamma_0\dot v=0$ on $\Gamma$.
Decompose $V_h|_\Gamma=\rho_h\nu+V_{h,\mathrm{tan}}$ with tangential component
$V_{h,\mathrm{tan}}\in C^{1,\beta}(\Gamma;\R^3)$. Since $\Gamma$ is
$C^{2,\beta}$, $u\in H^2(\Omega)$, and $\gamma_0u=0$, we have
$\nabla u\in H^1(\Omega;\C^3)$ and local $C^{2,\beta}$ boundary flattening
yields $V_{h,\mathrm{tan}}\cdot\gamma_0(\nabla u)=0$ in $H^{1/2}(\Gamma)$, so
\eqref{eq:rho-h} gives
\begin{equation}\label{eq:soft-normal-product}
 0=\gamma_0\dot v=\gamma_0(V_h\cdot\nabla u)
   =(V_h|_\Gamma)\cdot\gamma_0(\nabla u)
   =\rho_h\,\partial_\nu u\qquad\text{in }H^{1/2}(\Gamma).
\end{equation}

Assume for contradiction that $h\ne0$. By \eqref{eq:rho-coeff-injective} and
continuity of $\rho_h$, there exists a nonempty relatively open patch
$\Gamma'\subset\Gamma$ on which $\rho_h$ is nowhere zero; hence
\eqref{eq:soft-normal-product} and \eqref{eq:boundary-two} imply
\[
 \gamma_0u=0\quad\text{and}\quad\partial_\nu u=0\qquad\text{on }\Gamma'.
\]
Choose an open ball $B\subset B_R$ meeting both $D$ and $\Omega$ with
$B\cap\Gamma\subset\Gamma'$, and define
$\widetilde u:=\mathbf 1_{B\setminus\overline D}u$. Since $\gamma_0u=0$ on
$B\cap\Gamma$, we have $\widetilde u\in H^1(B)$ with
$\nabla\widetilde u=\mathbf 1_{B\setminus\overline D}\nabla u$. For every
$\varphi\in C_c^\infty(B)$, Green's first identity on $B\setminus\overline D$
(with outward normal $-\nu$ on $B\cap\Gamma$) gives
\[
 \int_B\bigl(\nabla\widetilde u\cdot\nabla\overline\varphi
   -k^2\widetilde u\overline\varphi\bigr)\dd x
 =\int_{B\setminus\overline D}\bigl(\nabla u\cdot\nabla\overline\varphi
   -k^2u\overline\varphi\bigr)\dd x
 =-\int_{B\cap\Gamma}\partial_\nu u\,\overline\varphi\dd s=0.
\]
Hence $(\Delta+k^2)\widetilde u=0$ in $B$. Since $\widetilde u=0$ on the
nonempty open set $B\cap D$, unique continuation in $B$ and in the connected
exterior $\R^3\setminus\overline D$ \cite[Chapter~2]{ColtonKress2013} implies
\[
 \widetilde u=0\text{ in }B
 \quad\Longrightarrow\quad
 u=0\text{ in }\R^3\setminus\overline D
 \quad\Longrightarrow\quad
 u_{\alpha,\Dir}^s(\cdot,\theta)=-u^i(\cdot,\theta)
 \text{ in }\R^3\setminus\overline D,
\]
contradicting $|u^i(\cdot,\theta)|=1$ and the $O(|x|^{-1})$ decay as
$|x|\to\infty$ in \eqref{eq:farfield}.
Therefore $h=0$.
\end{proof}

\subsection{Sound-hard boundary trace completeness and linearized injectivity}\label{subsec:hard-linearized}
For the Neumann problem we use all incident directions.

\begin{lemma}\label{lemma:trace-density}
Under Assumption~\ref{assumption:geometry}, fix $k>0$ and $\alpha\in\Theta$,
set $D=D_\alpha$ and $\Gamma=\partial D$, and write
$u_\theta:=u_{\alpha,\Neu}(\cdot,\theta)$ for $\theta\in\Sphere$. The
complex linear span of $\{u_\theta|_\Gamma:\theta\in\Sphere\}$ is dense in
$L^2(\Gamma;\C)$.
\end{lemma}
\begin{proof}
Write $u_\theta^s:=u_{\alpha,\Neu}^s(\cdot,\theta)$ for $\theta\in\Sphere$.
By Riesz representation and the Hahn--Banach theorem, every continuous
complex-linear functional on $L^2(\Gamma;\C)$ has the form
$g\mapsto\int_\Gamma fg\dd s$ for a unique $f\in L^2(\Gamma;\C)$; hence it
suffices to show that any $f\in L^2(\Gamma;\C)$ satisfying
\begin{equation}\label{eq:annihilator}
 \int_\Gamma f u_\theta\dd s=0\qquad(\theta\in\Sphere)
\end{equation}
vanishes in $L^2(\Gamma;\C)$. Fix $R>\max_{\Sphere}r_\alpha$ and set
$\Omega:=B_R\setminus\overline D$. Since
$\psi\mapsto-\int_\Gamma f(\gamma_0\overline\psi)\dd s$ belongs to $V_\Neu^*$,
invertibility of $\mathcal A_{0,\Neu}$ (Lemma~\ref{lemma:analytic-solution},
with $a_0$ as in \eqref{eq:t-form}) yields a unique $W\in H^1(\Omega)$
satisfying
\begin{equation}\label{eq:aux-neumann-weak}
 a_0(W,\psi)=-\int_\Gamma f(\gamma_0\overline\psi)\dd s
 \qquad(\psi\in H^1(\Omega)).
\end{equation}
Extending $W$ to $\R^3\setminus\overline{B_R}$ as the radiating exterior
Helmholtz solution with Dirichlet trace $\gamma_RW$ yields
$W\in H^1_{\mathrm{loc}}(\R^3\setminus\overline D)$ satisfying the Sommerfeld
radiation condition. Testing
\eqref{eq:aux-neumann-weak} with $\psi=\overline\varphi|_\Omega$ for any
$\varphi\in C_c^\infty(\R^3\setminus\overline D)$ and adding Green's first
identity on $\R^3\setminus\overline{B_R}$ cancels
$\langle T_k\gamma_RW,\gamma_R\psi\rangle$, so $(\Delta+k^2)W=0$
distributionally in $\R^3\setminus\overline D$; interior regularity
\cite[Theorem~4.16]{McLean2000} yields $W\in C^\infty(\R^3\setminus\overline D)$,
solving
\begin{equation}\label{eq:aux-neumann}
 (\Delta+k^2)W=0\quad\text{in }\R^3\setminus\overline D,\qquad
 \partial_\nu W=f\quad\text{on }\Gamma
\end{equation}
in the weak trace sense. Set $\Omega_L:=B_L\setminus\overline D$ for $L\ge R$.
When $L=R$, $T_k\gamma_RW=\partial_rW|_{\Gamma_R}$ turns
\eqref{eq:aux-neumann-weak} directly into the Green identity below; when
$L>R$, adding \eqref{eq:aux-neumann-weak} on $\Omega$ to Green's first identity
on $B_L\setminus\overline{B_R}$ cancels $\langle T_k\gamma_RW,\gamma_R\psi\rangle$
and yields
\begin{equation}\label{eq:aux-green-first}
 \int_{\Omega_L}(\nabla W\cdot\nabla\overline\psi-k^2W\overline\psi)\dd x
 =\int_{\partial B_L}(\partial_rW)\overline\psi\dd s
  -\int_\Gamma f(\gamma_0\overline\psi)\dd s
 \qquad(\psi\in H^1(\Omega_L)).
\end{equation}

Fix $\theta\in\Sphere$. On $\Gamma_R$ (where $W$ is smooth),
\eqref{eq:farfield-sphere} at $\hat x=-\theta$ (using
$e^{-ik(-\theta)\cdot y}=u^i(y,\theta)$) gives
\[
 4\pi W^\infty(-\theta)
 =\int_{\Gamma_R}\bigl(W\,\partial_ru^i(\cdot,\theta)
   -(\partial_rW)\,u^i(\cdot,\theta)\bigr)\dd s.
\]
Applying \eqref{eq:aux-green-first} on $\Omega=\Omega_R$ with
$\psi=\overline{u^i(\cdot,\theta)}$ and subtracting Green's first identity for
$u^i(\cdot,\theta)\in C^\infty(\overline\Omega)$ tested against $W\in H^1(\Omega)$
transfers the integral from $\Gamma_R$ to $\Gamma$:
\begin{equation}\label{eq:w-farfield-plane}
 4\pi W^\infty(-\theta)
 =\int_\Gamma\bigl(W\,\partial_\nu u^i(\cdot,\theta)
   -f\,u^i(\cdot,\theta)\bigr)\dd s.
\end{equation}
Similarly, because $u_\theta^s\in H^2(\Omega_L)$ (by Subsection~\ref{subsec:shape-velocities}),
applying \eqref{eq:aux-green-first} with $\psi=\overline{u_\theta^s}$ and
subtracting Green's first identity for $u_\theta^s$ tested against $W$ yields
\[
 0=\int_{\partial B_L}\bigl(u_\theta^s\,\partial_rW
    -W\,\partial_ru_\theta^s\bigr)\dd s
   +\int_\Gamma\bigl(W\,\partial_\nu u_\theta^s-u_\theta^sf\bigr)\dd s.
\]
By the identity $u_\theta^s\partial_rW-W\partial_ru_\theta^s
=u_\theta^s(\partial_rW-ikW)-W(\partial_ru_\theta^s-iku_\theta^s)$, the
Sommerfeld radiation condition and the uniform $O(L^{-1})$ decay as
$L\to\infty$ of the radiating solutions $W$ and $u_\theta^s$
\cite[Chapter~2]{ColtonKress2013} imply that the integral over $\partial B_L$
tends to $0$ as $L\to\infty$. Using
$\partial_\nu u_\theta^s=-\partial_\nu u^i(\cdot,\theta)$ on $\Gamma$ (from
$\partial_\nu u_\theta=0$), we obtain
\begin{equation}\label{eq:green-W-us}
 0=\int_\Gamma\bigl(W\,\partial_\nu u_\theta^s-u_\theta^sf\bigr)\dd s
  =-\int_\Gamma\bigl(W\,\partial_\nu u^i(\cdot,\theta)+u_\theta^sf\bigr)\dd s.
\end{equation}
Substituting \eqref{eq:green-W-us} into \eqref{eq:w-farfield-plane} and
invoking \eqref{eq:annihilator} yields
\begin{equation}\label{eq:mixed-reciprocity-density}
 4\pi W^\infty(-\theta)
 =-\int_\Gamma f\bigl(u^i(\cdot,\theta)+u_\theta^s\bigr)\dd s
 =-\int_\Gamma fu_\theta\dd s=0
 \qquad(\theta\in\Sphere).
\end{equation}
Thus $W^\infty=0$ on $\Sphere$, and Rellich's lemma and unique continuation
\cite[Chapter~2]{ColtonKress2013} give $W=0$ in $\R^3\setminus\overline D$.
By \eqref{eq:aux-neumann-weak},
\[
 \int_\Gamma f(\gamma_0\overline\psi)\dd s=-a_0(0,\psi)=0
 \qquad(\psi\in H^1(\Omega)).
\]
Since $\gamma_0:H^1(\Omega)\to H^{1/2}(\Gamma)$ is surjective and
$H^{1/2}(\Gamma)$ is dense in $L^2(\Gamma;\C)$, we conclude $f=0$ in
$L^2(\Gamma;\C)$. Hence the annihilator of
$\operatorname{span}_\C\{u_\theta|_\Gamma:\theta\in\Sphere\}$ is $\{0\}$, which
proves density in $L^2(\Gamma;\C)$.
\end{proof}

For related density results in two dimensions, see \cite{ColtonKirsch1984}.
We apply Lemma~\ref{lemma:trace-density} to the differentiated Neumann
identity \eqref{eq:t-form}, choosing a test function equal to one near
$\supp V$.

\begin{proposition}\label{proposition:hard-normal-linearized}
Under Assumption~\ref{assumption:geometry}, fix $k>0$ and $\alpha\in\Theta$,
set $D=D_\alpha$, $\Gamma=\partial D$, and $\nu=\nu_\alpha$, let
$V\in C_c^{1,\beta}(\R^3;\R^3)$ be a real vector field, and set
$\rho:=V\cdot\nu$ on $\Gamma$. If
\[
 (w_{V,\theta}^{\Neu})^\infty(\hat x)=0
 \qquad(\hat x,\theta\in\Sphere),
\]
where $w_{V,\theta}^{\Neu}$ is defined by
\eqref{eq:physical-derivative}--\eqref{eq:physical-derivative-ff}, then
$\rho=0$ on $\Gamma$.
\end{proposition}
\begin{proof}
Fix $\theta\in\Sphere$ and take $u_\theta=u_{\alpha,\Neu}(\cdot,\theta)$ in the
fixed-domain construction of Subsection~\ref{subsec:shape-velocities}. By
\eqref{eq:vanishing-physical-derivative}, $\dot v=V\cdot\nabla u_\theta$ in
$\Omega$. The coefficient derivatives of $q_t=\det(I_3+t\mathrm DV)$ and
$A_t=q_tJ_t^{-1}J_t^{-T}$ at $t=0$ are
\[
 q'_0=\operatorname{div}V,\qquad
 A'_0=(\operatorname{div}V)I_3-\mathrm DV-\mathrm DV^T.
\]
Differentiating $a_t(v_t,\psi)=\ell_\theta(\psi)$ (from \eqref{eq:t-form} and
\eqref{eq:rhs}) at $t=0$ gives, for every $\psi\in V_\Neu=H^1(\Omega)$,
\begin{equation}\label{eq:hard-material-derivative}
 a_0(\dot v,\psi)
 =\int_\Omega\Bigl[
   \bigl(\mathrm DV+\mathrm DV^T-(\operatorname{div}V)I_3\bigr)\nabla u_\theta
     \cdot\nabla\overline\psi
   +k^2(\operatorname{div}V)u_\theta\overline\psi
 \Bigr]\dd x.
\end{equation}
Choose a real cutoff $\zeta\in C_c^\infty(B_R;\R)$ with $\zeta=1$ on an open
neighborhood of $\supp V$, and substitute $\psi=\zeta|_\Omega$ into
\eqref{eq:hard-material-derivative}. Then $\gamma_R\zeta=0$, while $V$,
$\mathrm DV$, $\dot v=V\cdot\nabla u_\theta$, and hence $\nabla\dot v$ vanish
a.e.\ on an open neighborhood of $\supp\nabla\zeta\cap\Omega$. Since $\zeta=1$
on $\supp V$, identity \eqref{eq:hard-material-derivative} simplifies to
\[
 -k^2\int_\Omega(V\cdot\nabla u_\theta)\dd x
 =k^2\int_\Omega(\operatorname{div}V)u_\theta\dd x.
\]
Because $k>0$, $u_\theta V\in H^1(\Omega;\C^3)$, $V=0$ on $\Gamma_R$, and the
outward unit normal of $\Omega$ on $\Gamma$ is $-\nu$, dividing by $k^2$ and
applying the divergence theorem yield
\begin{equation}\label{eq:density-identity}
 0=\int_\Omega\operatorname{div}(u_\theta V)\dd x
  =-\int_\Gamma\rho u_\theta\dd s.
\end{equation}
Identity \eqref{eq:density-identity} holds for every $\theta\in\Sphere$. Since
$\rho\in C^{1,\beta}(\Gamma)\subset L^2(\Gamma;\C)$,
Lemma~\ref{lemma:trace-density} yields $\int_\Gamma\rho g\dd s=0$ for all
$g\in L^2(\Gamma;\C)$, hence $\rho=0$ a.e.\ on $\Gamma$, and continuity of
$\rho$ implies $\rho=0$ everywhere on $\Gamma$.
\end{proof}

\begin{remark}
Proposition~\ref{proposition:hard-normal-linearized} applies to every
prescribed real normal velocity $\rho\in C^{1,\beta}(\Gamma)$: the boundary
field $\rho\nu\in C^{1,\beta}(\Gamma;\R^3)$ admits an explicit compactly
supported extension $V\in C_c^{1,\beta}(\R^3;\R^3)$ given by
$V(x)=\chi_0(|x|)(\rho\nu)(X_\alpha(x/|x|))$ ($x\ne0$), $V(0)=0$, where
$\chi_0\in C_c^\infty((0,R))$ equals $1$ on
$[\min_{\Sphere}r_\alpha,\max_{\Sphere}r_\alpha]$. For the radial coefficient
model \eqref{eq:eta-h}, the ambient perturbation $V_h$ is smooth and its normal
component $\rho_h$ is automatically $C^{1,\beta}(\Gamma)$.
\end{remark}

Combining Propositions~\ref{proposition:soft-linearized}
and~\ref{proposition:hard-normal-linearized} now yields the full-data
linearized injectivity required for random immersion.

\begin{corollary}\label{corollary:full-linearized}
Under Assumption~\ref{assumption:geometry}, fix $k>0$. For every
$\alpha\in\Theta$, $h\in\R^d$, and $\BC\in\{\Dir,\Neu\}$,
\begin{equation}\label{eq:full-linearized-injective}
 \mathrm d\F_\BC(\alpha)[h]=0\text{ on }Z
 \quad\Longrightarrow\quad h=0.
\end{equation}
For $\BC=\Dir$, Proposition~\ref{proposition:soft-linearized} gives the
stronger conclusion at any single fixed incident direction $\theta\in\Sphere$.
\end{corollary}
\begin{proof}
By \eqref{eq:full-map-derivative} and \eqref{eq:radial-physical-derivative},
$\bigl(\mathrm d\F_\BC(\alpha)[h]\bigr)(\hat x,\theta)
=\mathrm d_\alpha u_{\alpha,\BC}^\infty(\hat x,\theta)[h]
=(w_{V_h,\theta}^\BC)^\infty(\hat x)$ for all $(\hat x,\theta)\in Z$. For
$\BC=\Dir$, fixing any $\theta\in\Sphere$ and applying
Proposition~\ref{proposition:soft-linearized} gives $h=0$. For $\BC=\Neu$,
applying Proposition~\ref{proposition:hard-normal-linearized} with $V=V_h$ and
then \eqref{eq:rho-coeff-injective} gives
\[
 \mathrm d\F_\Neu(\alpha)[h]=0\text{ on }Z
 \quad\Longrightarrow\quad (w_{V_h,\theta}^\Neu)^\infty=0\ (\theta\in\Sphere)
 \quad\Longrightarrow\quad \rho_h=0\text{ on }\Gamma
 \quad\Longrightarrow\quad h=0.
 \qedhere
\]
\end{proof}

\section{Random immersion and compact-set stability}\label{sec:stability}
We apply Lemma~\ref{lemma:incidence} to the directional derivatives of
the far-field pattern. By \eqref{eq:full-linearized-injective}, each
nonzero direction gives a function of the angular variables that is not
identically zero.

\subsection{Immersion and stability on the full parameter space}\label{subsec:dense-stability}

\begin{theorem}\label{theorem:immersion}
Under Assumption~\ref{assumption:geometry}, the sampling law \eqref{eq:law},
and the sampling convention of Section~\ref{sec:random}, fix $k>0$ and an
integer $M\ge2d$. For each $\BC\in\{\Dir,\Neu\}$, there exists a Borel set
$\mathcal N_{M,\BC}^{\mathrm{imm}}\subset Z^M$ with
$\mu^{\otimes M}(\mathcal N_{M,\BC}^{\mathrm{imm}})=0$ such that, for every
$\mathbf z\notin\mathcal N_{M,\BC}^{\mathrm{imm}}$,
\[
 \mathrm d\F_{\BC,\mathbf z}(\alpha):\R^d\longrightarrow\C^M
\]
is injective for every $\alpha\in\Theta$ simultaneously. In particular,
$\mathcal N_{M,\Dir}^{\mathrm{imm}}\cup\mathcal N_{M,\Neu}^{\mathrm{imm}}$ is
Borel and $\mu^{\otimes M}$-null, giving a single probability-one event for
both boundary conditions separately.
\end{theorem}
\begin{proof}
Fix $\BC\in\{\Dir,\Neu\}$, write $\mathbb S^{d-1}:=\{h\in\R^d:|h|=1\}$, and consider
the second-countable real-analytic manifold
\[
 P:=\Theta\times\mathbb S^{d-1},\qquad \dim P=2d-1
\]
(for $d=1$, $\mathbb S^0=\{-1,1\}$ consists of two zero-dimensional components, and
$\dim P=1$). By Theorem~\ref{theorem:analytic}, $\F_{\BC,\mathbf z}$ is real
analytic on $\Theta$ for every $\mathbf z=(z_1,\ldots,z_M)\in Z^M$, with
differential
\begin{align*}
 \mathrm d\F_{\BC,\mathbf z}(\alpha)[h]
 &=\bigl(\Psi_\BC^{\mathrm{lin}}((\alpha,h),z_1),\ldots,
        \Psi_\BC^{\mathrm{lin}}((\alpha,h),z_M)\bigr),\\
 \Psi_\BC^{\mathrm{lin}}((\alpha,h),z)
 &:=\mathrm d_\alpha u_{\alpha,\BC}^\infty(z)[h]
 =\sum_{j=1}^d h_j\,\partial_{\alpha_j}u_{\alpha,\BC}^\infty(z).
\end{align*}
Hence $\Psi_\BC^{\mathrm{lin}}:P\times Z\to\C$ is jointly real analytic. For
every $(\alpha,h)\in P$, Corollary~\ref{corollary:full-linearized} and
\eqref{eq:full-map-derivative} yield
$\Psi_\BC^{\mathrm{lin}}((\alpha,h),\cdot)\not\equiv0$ on $Z$. Applying
Lemma~\ref{lemma:incidence} (with $N=Z$, $q=4$, $p=2d-1$, and $M\ge2d>p$)
produces a Borel exceptional set $\mathcal N_{M,\BC}^{\mathrm{imm}}\subset Z^M$
satisfying
\[
 \mathrm{vol}_Z^{\otimes M}(\mathcal N_{M,\BC}^{\mathrm{imm}})=0
 \quad\Longrightarrow\quad
 \mu^{\otimes M}(\mathcal N_{M,\BC}^{\mathrm{imm}})=0,
\]
by \eqref{eq:product-law}. For every
$\mathbf z\notin\mathcal N_{M,\BC}^{\mathrm{imm}}$, every $\alpha\in\Theta$,
and every $0\ne h\in\R^d$, real-linearity gives
\[
 \mathrm d\F_{\BC,\mathbf z}(\alpha)[h]
 =|h|\,\mathrm d\F_{\BC,\mathbf z}(\alpha)\!\left[\frac{h}{|h|}\right]\ne0,
\]
so $\ker\mathrm d\F_{\BC,\mathbf z}(\alpha)=\{0\}$. Finally,
$\mathcal N_{M,\Dir}^{\mathrm{imm}}\cup\mathcal N_{M,\Neu}^{\mathrm{imm}}$ is
Borel and $\mu^{\otimes M}$-null, yielding a common probability-one event for
both boundary conditions.
\end{proof}

\begin{remark}
Since the differential is linear, it suffices to test unit vectors.
The parameter space $\Theta\times\mathbb S^{d-1}$ has dimension $2d-1$,
which accounts for the difference of one sample between
Theorems~\ref{theorem:immersion} and~\ref{theorem:main}.
\end{remark}

\begin{theorem}\label{theorem:compact-stability}
Under Assumption~\ref{assumption:geometry}, the sampling law \eqref{eq:law},
and the sampling convention of Section~\ref{sec:random}, fix $k>0$ and an
integer $M\ge2d+1$. For each $\BC\in\{\Dir,\Neu\}$, there exists a Borel
probability-one set $\mathcal G_{M,\BC}\subset Z^M$ such that, for every
$\mathbf z\in\mathcal G_{M,\BC}$ and every compact $K\subset\Theta$ (with
$\mathcal G_{M,\BC}$ independent of $K$), there exists $C_\BC(K,\mathbf z)>0$
with
\begin{equation}\label{eq:compact-lipschitz}
 |\alpha_1-\alpha_2|
 \le C_\BC(K,\mathbf z)
 \norm{\F_{\BC,\mathbf z}(\alpha_1)-
       \F_{\BC,\mathbf z}(\alpha_2)}_{\ell^2}
 \qquad(\alpha_1,\alpha_2\in K).
\end{equation}
Moreover, $\mathcal G_{M,\Dir}\cap\mathcal G_{M,\Neu}$ is a common Borel
probability-one set for both boundary conditions separately.
\end{theorem}
\begin{proof}
Fix $\BC\in\{\Dir,\Neu\}$. Since $M\ge2d+1>2d$, both
Theorems~\ref{theorem:main} and~\ref{theorem:immersion} apply; define
\[
 \mathcal G_{M,\BC}:=(Z^M\setminus\mathcal N_{M,\BC})
 \cap(Z^M\setminus\mathcal N_{M,\BC}^{\mathrm{imm}}),
\]
which is Borel, satisfies $\mu^{\otimes M}(\mathcal G_{M,\BC})=1$, and does not
depend on $K$. Fix $\mathbf z\in\mathcal G_{M,\BC}$ and a compact set
$K\subset\Theta$. If $K$ contains at most one point, then $\alpha_1=\alpha_2$
for all $\alpha_1,\alpha_2\in K$, so \eqref{eq:compact-lipschitz} holds vacuously
for every $C_\BC(K,\mathbf z)>0$. Otherwise, let $K_c:=\conv K$ denote the
convex hull of $K$. By Carath\'eodory's theorem in $\R^d$ and the convexity of
$\Theta$ \eqref{eq:theta-convex}, $K_c$ is compact, convex, and satisfies
$K\subset K_c\subset\Theta$. By Theorem~\ref{theorem:analytic} and the
definition of $\mathcal G_{M,\BC}$,
\[
 \F_{\BC,\mathbf z}\in C^1(\Theta;\C^M),\qquad
 \F_{\BC,\mathbf z}\text{ is injective on }\Theta,\qquad
 \ker\mathrm d\F_{\BC,\mathbf z}(\alpha)=\{0\}
 \quad(\alpha\in\Theta).
\]
Applying \cite[Theorem~2.1]{Bourgeois2013} with ambient and model spaces
$V=V_N=\R^d$, data space $H=\C^M$ (viewed as a real Banach space with norm
$\norm{\cdot}_{\ell^2}$), open set $U=\Theta$, and compact convex set
$K_c\subset\Theta$ yields a constant $C_\BC(K,\mathbf z)>0$ such that
\eqref{eq:compact-lipschitz} holds on $K_c$, and hence on $K\subset K_c$.
Finally, $\mathcal G_{M,\Dir}\cap\mathcal G_{M,\Neu}$ has probability one and
serves each boundary condition separately on a single probability-one event.
\end{proof}

Passing to the measurable infimum of normalized data secants gives a
deterministic stability constant at any prescribed confidence level.

\begin{corollary}\label{corollary:high-prob-stability}
Under the assumptions of Theorem~\ref{theorem:compact-stability}, fix
$\BC\in\{\Dir,\Neu\}$, a compact set $K\subset\Theta$, and
$\varepsilon\in(0,1)$. There exists a deterministic constant
$0<C_{\BC,K,\varepsilon}<\infty$, depending on the fixed geometric model, $k$,
$K$, $\varepsilon$, $M$, the sampling law $\mu$, and $\BC$, but not on the
realized sampling system $\mathbf z$, such that with probability at least
$1-\varepsilon$,
\[
 |\alpha_1-\alpha_2|
 \le C_{\BC,K,\varepsilon}
 \norm{\F_{\BC,\mathbf z}(\alpha_1)-
       \F_{\BC,\mathbf z}(\alpha_2)}_{\ell^2}
 \qquad(\alpha_1,\alpha_2\in K).
\]
\end{corollary}
\begin{proof}
If $K$ contains at most one point, the stated inverse Lipschitz bound holds with
probability one for any $C_{\BC,K,\varepsilon}>0$. Suppose now that $K$ has at
least two points, and choose a countable dense subset $K_0\subset K$
(necessarily containing at least two points). For distinct
$\alpha,\widetilde\alpha\in K$, define
\[
 Q_{\BC,\mathbf z}(\alpha,\widetilde\alpha)
 :=\frac{\norm{\F_{\BC,\mathbf z}(\alpha)-
               \F_{\BC,\mathbf z}(\widetilde\alpha)}_{\ell^2}}
        {|\alpha-\widetilde\alpha|},
 \qquad
 c_{\BC,K}(\mathbf z)
 :=\inf_{\substack{\alpha,\widetilde\alpha\in K_0\\ \alpha\ne\widetilde\alpha}}
   Q_{\BC,\mathbf z}(\alpha,\widetilde\alpha).
\]
By Theorem~\ref{theorem:analytic}, each map
$\mathbf z\mapsto Q_{\BC,\mathbf z}(\alpha,\widetilde\alpha)$ is continuous on
$Z^M$, so $c_{\BC,K}$ is a countable pointwise infimum of continuous functions
and hence Borel measurable on $Z^M$. Since $K_0\subset K$,
$\inf_{\alpha,\widetilde\alpha\in K,\,\alpha\ne\widetilde\alpha}
Q_{\BC,\mathbf z}(\alpha,\widetilde\alpha)\le c_{\BC,K}(\mathbf z)$.
Conversely, for any distinct $\alpha,\widetilde\alpha\in K$, choose sequences
$\alpha_m,\widetilde\alpha_m\in K_0$ with $\alpha_m\to\alpha$ and
$\widetilde\alpha_m\to\widetilde\alpha$; then $\alpha_m\ne\widetilde\alpha_m$
for all sufficiently large $m$, and continuity of $\F_{\BC,\mathbf z}$ on
$\Theta$ (Theorem~\ref{theorem:analytic}) gives
\[
 c_{\BC,K}(\mathbf z)\le Q_{\BC,\mathbf z}(\alpha_m,\widetilde\alpha_m)
 \longrightarrow Q_{\BC,\mathbf z}(\alpha,\widetilde\alpha)
 \qquad(m\to\infty),
\]
whence $c_{\BC,K}(\mathbf z)=\inf\{Q_{\BC,\mathbf z}(\alpha,\widetilde\alpha):
\alpha,\widetilde\alpha\in K,\ \alpha\ne\widetilde\alpha\}$. By
Theorem~\ref{theorem:compact-stability},
$c_{\BC,K}(\mathbf z)\ge C_\BC(K,\mathbf z)^{-1}>0$ for every
$\mathbf z\in\mathcal G_{M,\BC}$. Because the Borel sets
$A_n:=\{\mathbf z\in Z^M:c_{\BC,K}(\mathbf z)\ge1/n\}$ (for integers $n\ge1$)
satisfy $A_1\subset A_2\subset\cdots$ and
$\bigcup_{n=1}^\infty A_n=\{\mathbf z\in Z^M:c_{\BC,K}(\mathbf z)>0\}$,
continuity of $\mu^{\otimes M}$ from below gives
\[
 \lim_{n\to\infty}\mu^{\otimes M}(A_n)
 =\mu^{\otimes M}\bigl(\{\mathbf z\in Z^M:c_{\BC,K}(\mathbf z)>0\}\bigr)=1.
\]
Since $\varepsilon\in(0,1)$, there exists an integer $n\ge1$ such that
$\mu^{\otimes M}(A_n)\ge1-\varepsilon$; setting $C_{\BC,K,\varepsilon}:=n$
yields the stated inverse Lipschitz estimate on $A_n$.
\end{proof}

\subsection{Differential injectivity and stability for sparse parameters}
\label{subsec:sparse-stability}
For sparse models, two sequences in $\Theta_s$ may approach a common limit in
$E_I\cap E_J=E_{I\cap J}$ through different supports $I$ and $J$.
Their normalized differences belong to $E_I+E_J=E_{I\cup J}$.
We therefore test the differential at points of $\Theta\cap E_{I\cap J}$
in all directions of $E_{I\cup J}$.

\begin{theorem}\label{theorem:sparse-differential}
Under Assumption~\ref{assumption:geometry}, the sampling law \eqref{eq:law},
and the sampling convention of Section~\ref{sec:random}, fix $k>0$, an integer
$1\le s\le d$, and an integer $M\ge2s$. There exists a Borel set
$\mathcal N_{M,s}^{\mathrm{lin}}\subset Z^M$ with
$\mu^{\otimes M}(\mathcal N_{M,s}^{\mathrm{lin}})=0$ such that, for every
$\mathbf z\notin\mathcal N_{M,s}^{\mathrm{lin}}$, both $\BC\in\{\Dir,\Neu\}$
separately, and all supports $I,J\subset\{1,\ldots,d\}$ with $|I|,|J|\le s$,
\[
 \alpha\in\Theta\cap E_{I\cap J},\quad 0\ne h\in E_{I\cup J}
 \qquad\Longrightarrow\qquad
 \mathrm d\F_{\BC,\mathbf z}(\alpha)[h]\ne0.
\]
\end{theorem}
\begin{proof}
Fix $\BC\in\{\Dir,\Neu\}$ and supports $I,J\subset\{1,\ldots,d\}$ with
$|I|,|J|\le s$. When $I=J=\varnothing$, $E_{I\cup J}=\{0\}$ and the condition
$0\ne h\in E_{I\cup J}$ is vacuous. Assume therefore that $I\cup J\ne\varnothing$.
Write $\mathbb S(E):=\{h\in E:|h|=1\}$ for the unit sphere of a nonzero subspace
$E\subset\R^d$, and consider
\[
 P_{I,J}^{\mathrm{lin}}:=(\Theta\cap E_{I\cap J})\times\mathbb S(E_{I\cup J}).
\]
Since $0\in\Theta$, the open subset $\Theta\cap E_{I\cap J}$ of $E_{I\cap J}$
is nonempty of dimension $|I\cap J|$ (equal to $\{0\}$ of dimension $0$ when
$I\cap J=\varnothing$), while $\mathbb S(E_{I\cup J})$ has dimension $|I\cup J|-1\ge0$
(with $\mathbb S(E_{I\cup J})\cong\mathbb S^0$ when $|I\cup J|=1$). Thus
$P_{I,J}^{\mathrm{lin}}$ is a second-countable real-analytic manifold of
dimension
\[
 \dim P_{I,J}^{\mathrm{lin}}=|I\cap J|+|I\cup J|-1=|I|+|J|-1\le2s-1.
\]
By Theorem~\ref{theorem:analytic}, Corollary~\ref{corollary:full-linearized},
and \eqref{eq:full-map-derivative}, the map
$\Psi_\BC^{\mathrm{lin}}((\alpha,h),z)=\mathrm d_\alpha u_{\alpha,\BC}^\infty(z)[h]$ is
jointly real analytic on $P_{I,J}^{\mathrm{lin}}\times Z$ and satisfies
$\Psi_\BC^{\mathrm{lin}}((\alpha,h),\cdot)\not\equiv0$ on $Z$ for every
$(\alpha,h)\in P_{I,J}^{\mathrm{lin}}$. Since $M\ge2s>|I|+|J|-1$,
Lemma~\ref{lemma:incidence} (with $N=Z$, $q=4$) and \eqref{eq:product-law}
yield a Borel set $\mathcal N_{M,\BC,I,J}^{\mathrm{lin}}\subset Z^M$ with
$\mu^{\otimes M}(\mathcal N_{M,\BC,I,J}^{\mathrm{lin}})=0$ outside which
$\mathrm d\F_{\BC,\mathbf z}(\alpha)[h]\ne0$ for all
$(\alpha,h)\in P_{I,J}^{\mathrm{lin}}$, and hence for all
$\alpha\in\Theta\cap E_{I\cap J}$ and $0\ne h\in E_{I\cup J}$ by
real-linearity $\mathrm d\F_{\BC,\mathbf z}(\alpha)[h]
=|h|\,\mathrm d\F_{\BC,\mathbf z}(\alpha)[h/|h|]$. Setting
\[
 \mathcal N_{M,s}^{\mathrm{lin}}
 :=\bigcup_{\BC\in\{\Dir,\Neu\}}
   \bigcup_{\substack{|I|,|J|\le s\\ I\cup J\ne\varnothing}}
   \mathcal N_{M,\BC,I,J}^{\mathrm{lin}}
\]
gives a finite union of Borel null sets with the required property.
\end{proof}

By Theorem~\ref{theorem:sparse-differential}, the differential at each
$\alpha\in\Theta\cap E_{I\cap J}$ is injective on $E_{I\cup J}$ almost
surely. This controls limiting secant directions arising from distinct
supports.
Combining Theorems~\ref{theorem:sparse} and~\ref{theorem:sparse-differential}
yields the sparse compact-set stability estimate below.

\begin{theorem}\label{theorem:sparse-stability}
Under Assumption~\ref{assumption:geometry}, the sampling law \eqref{eq:law},
and the sampling convention of Section~\ref{sec:random}, fix $k>0$, an integer
$1\le s\le d$, and an integer $M\ge2s+1$. There exists a common Borel
probability-one set $\mathcal G_{M,s}\subset Z^M$ such that, for every
$\mathbf z\in\mathcal G_{M,s}$, both $\BC\in\{\Dir,\Neu\}$ separately, and
every compact $K\subset\Theta_s$ (with $\mathcal G_{M,s}$ independent of $K$),
there exists $C_{\BC,s}(K,\mathbf z)>0$ satisfying
\begin{equation}\label{eq:sparse-lipschitz}
 |\alpha_1-\alpha_2|
 \le C_{\BC,s}(K,\mathbf z)
 \norm{\F_{\BC,\mathbf z}(\alpha_1)-
       \F_{\BC,\mathbf z}(\alpha_2)}_{\ell^2}
 \qquad(\alpha_1,\alpha_2\in K).
\end{equation}
\end{theorem}
\begin{proof}
Since $M\ge2s+1>2s$, both Theorems~\ref{theorem:sparse}
and~\ref{theorem:sparse-differential} apply; define
\[
 \mathcal G_{M,s}:=(Z^M\setminus\mathcal N_{M,s})
 \cap(Z^M\setminus\mathcal N_{M,s}^{\mathrm{lin}}),
\]
which is Borel, satisfies $\mu^{\otimes M}(\mathcal G_{M,s})=1$, and does not
depend on $K$. Fix $\mathbf z\in\mathcal G_{M,s}$, $\BC\in\{\Dir,\Neu\}$, and a
compact set $K\subset\Theta_s$. If $K$ contains at most one point, then
$\alpha_1=\alpha_2$ for all $\alpha_1,\alpha_2\in K$, so
\eqref{eq:sparse-lipschitz} holds vacuously for every
$C_{\BC,s}(K,\mathbf z)>0$.

Suppose for contradiction that \eqref{eq:sparse-lipschitz} fails for every
$C_{\BC,s}(K,\mathbf z)>0$. Then there exist sequences of distinct points
$\alpha_n,\widetilde\alpha_n\in K$ such that
\begin{equation}\label{eq:normalized-secants}
 \frac{\norm{\F_{\BC,\mathbf z}(\alpha_n)-
             \F_{\BC,\mathbf z}(\widetilde\alpha_n)}_{\ell^2}}
      {|\alpha_n-\widetilde\alpha_n|}\longrightarrow0
 \qquad(n\to\infty).
\end{equation}
Since $K\subset\Theta_s=\bigcup_{|I|\le s}(\Theta\cap E_I)$ and only finitely
many pairs $(I,J)$ with $I,J\subset\{1,\ldots,d\}$ and $|I|,|J|\le s$ exist,
passing to a subsequence fixes $I,J$ with $|I|,|J|\le s$ such that
$\alpha_n\in K\cap E_I$ and $\widetilde\alpha_n\in K\cap E_J$ for all $n$.
Because $K$ is compact and $E_I,E_J$ are closed subspaces, $K\cap E_I$ and
$K\cap E_J$ are compact; passing to a further subsequence gives
\[
 \alpha_n\longrightarrow\alpha\in K\cap E_I,\qquad
 \widetilde\alpha_n\longrightarrow\widetilde\alpha\in K\cap E_J.
\]
If $\alpha\ne\widetilde\alpha$, then boundedness of
$|\alpha_n-\widetilde\alpha_n|$, \eqref{eq:normalized-secants}, and continuity
of $\F_{\BC,\mathbf z}$ on $\Theta$ (Theorem~\ref{theorem:analytic}) imply
$\F_{\BC,\mathbf z}(\alpha)=\F_{\BC,\mathbf z}(\widetilde\alpha)$,
contradicting Theorem~\ref{theorem:sparse} since
$\alpha,\widetilde\alpha\in K\subset\Theta_s$.

Hence $\alpha=\widetilde\alpha\in K\cap E_I\cap E_J\subset\Theta\cap E_{I\cap J}$.
Moreover, $0\ne\alpha_n-\widetilde\alpha_n\in E_I+E_J=E_{I\cup J}$, so
$E_{I\cup J}\ne\{0\}$ and
\[
 h_n:=\frac{\alpha_n-\widetilde\alpha_n}{|\alpha_n-\widetilde\alpha_n|}
 \in\mathbb S(E_{I\cup J}).
\]
By compactness of $\mathbb S(E_{I\cup J})$, a further subsequence satisfies
$h_n\to h\in\mathbb S(E_{I\cup J})\subset E_{I\cup J}\setminus\{0\}$. Since $\Theta$
is convex \eqref{eq:theta-convex} and $\alpha_n,\widetilde\alpha_n\in K\subset\Theta$,
each segment $\gamma_n(t):=\widetilde\alpha_n+t(\alpha_n-\widetilde\alpha_n)$
($t\in[0,1]$) lies in $\Theta$ and satisfies
$\sup_{t\in[0,1]}|\gamma_n(t)-\alpha|\to0$. By Theorem~\ref{theorem:analytic},
$\F_{\BC,\mathbf z}\in C^1(\Theta;\C^M)$, so the fundamental theorem of
calculus and uniform convergence of the integrand on $[0,1]$ yield
\[
 \frac{\F_{\BC,\mathbf z}(\alpha_n)-\F_{\BC,\mathbf z}(\widetilde\alpha_n)}
      {|\alpha_n-\widetilde\alpha_n|}
 =\int_0^1\mathrm d\F_{\BC,\mathbf z}(\gamma_n(t))[h_n]\dd t
 \longrightarrow\mathrm d\F_{\BC,\mathbf z}(\alpha)[h]\ne0,
\]
where $\mathrm d\F_{\BC,\mathbf z}(\alpha)[h]\ne0$ holds by
Theorem~\ref{theorem:sparse-differential}. Taking $\ell^2$ norms gives
\[
 \lim_{n\to\infty}\frac{\norm{\F_{\BC,\mathbf z}(\alpha_n)-
   \F_{\BC,\mathbf z}(\widetilde\alpha_n)}_{\ell^2}}
   {|\alpha_n-\widetilde\alpha_n|}
 =\norm{\mathrm d\F_{\BC,\mathbf z}(\alpha)[h]}_{\ell^2}>0,
\]
contradicting \eqref{eq:normalized-secants}.
\end{proof}

\begin{remark}
The convexity hypothesis of \cite[Theorem~2.1]{Bourgeois2013} is relevant
here. For compact $K\subset\Theta_s$, the convex hull of $K$ need not lie
in $\Theta_s$. The proof of Theorem~\ref{theorem:sparse-stability}
uses convexity of the ambient admissible domain $\Theta$ to integrate along
segments $\gamma_n(t)$ and invokes the cross-support differential injectivity
of Theorem~\ref{theorem:sparse-differential} at the common limit
$\alpha\in\Theta\cap E_{I\cap J}$.
\end{remark}

\begin{corollary}\label{corollary:sparse-high-prob}
Under the assumptions of Theorem~\ref{theorem:sparse-stability}, fix
$\BC\in\{\Dir,\Neu\}$, a compact set $K\subset\Theta_s$, and
$\varepsilon\in(0,1)$. There exists a deterministic constant
$0<C_{\BC,s,K,\varepsilon}<\infty$, depending on the fixed geometric model,
$k$, $s$, $K$, $\varepsilon$, $M$, the sampling law $\mu$, and $\BC$, but not
on the realized sampling system $\mathbf z$, such that with probability at
least $1-\varepsilon$,
\[
 |\alpha_1-\alpha_2|
 \le C_{\BC,s,K,\varepsilon}
 \norm{\F_{\BC,\mathbf z}(\alpha_1)-
       \F_{\BC,\mathbf z}(\alpha_2)}_{\ell^2}
 \qquad(\alpha_1,\alpha_2\in K).
\]
\end{corollary}
\begin{proof}
Since $K\subset\Theta_s\subset\R^d$ is compact and hence separable, repeating
the measurable infimum and quantile proof of
Corollary~\ref{corollary:high-prob-stability} with
Theorem~\ref{theorem:sparse-stability} in place of
Theorem~\ref{theorem:compact-stability} yields $C_{\BC,s,K,\varepsilon}$.
\end{proof}

\end{document}